\documentclass[twoside,a4paper]{amsart}
\usepackage[T1]{fontenc}
\usepackage[utf8]{inputenc}
\usepackage{lmodern}
\usepackage{amsmath,amssymb,amsthm}
\usepackage{graphicx}
\usepackage[totalwidth=16cm,totalheight=24cm]{geometry}
\usepackage[expansion=false]{microtype}
\usepackage{cite}
\usepackage{color}
\definecolor{PaperURL}{rgb}{0,1,1}
\usepackage[unicode]{hyperref}
\hypersetup{
  colorlinks=false, pdfborder={0 0 0},
  citecolor=green, linkcolor=red, urlcolor=PaperURL
}
\makeatletter
\newsavebox{\PaperLinkBox}
\AtBeginDocument{%
  \def\Hy@colorlink#1{%
    \begingroup
    \edef\PaperFrameColor{#1}%
    \setbox\PaperLinkBox=\hbox\bgroup
  }%
  \def\Hy@endcolorlink{%
    \egroup
    \smash{\rlap{%
      \kern-1.5pt%
      \color{\PaperFrameColor}%
      \fboxrule=1pt\relax
      \fboxsep=.5pt\relax
      \fbox{\rule[-.25em]{0pt}{1em}\kern\wd\PaperLinkBox}%
    }}%
    \box\PaperLinkBox
    \endgroup
  }%
}
\makeatother
\hypersetup{
  pdftitle={Grafting, cosmological levels, harmonic maps, and the universal Teichm\"uller space},
  pdfauthor={Mehdi Belraouti and Abderrahim Mesbah}
}

\newtheorem{theorem}{Theorem}[section]
\newtheorem{proposition}[theorem]{Proposition}
\newtheorem{definition}[theorem]{Definition}
\newtheorem{remark}[theorem]{Remark}
\newtheorem{question}[theorem]{Question}
\newtheorem{lemma}[theorem]{Lemma}

\newcommand{\C}{{\mathbb C}}
\newcommand{\D}{\mathbb{D}}
\newcommand{\N}{{\mathbb N}}
\newcommand{\R}{{\mathbb R}}
\newcommand{\PSL}{\mathrm{PSL}}
\newcommand{\II}{\mathrm{II}}
\newcommand{\III}{\mathrm{III}}

\title[Grafting and the universal Teichm\"uller space]{Grafting, cosmological levels, harmonic maps, and the universal Teichm\"uller space}

\author{Mehdi Belraouti}
\address{Mehdi Belraouti \newline
National Higher School of Mathematics,
P.O. Box 75 Mahelma 16093,
Sidi Abdellah (Algiers), Algeria.}
\email{mehdi.belraouti@nhsm.edu.dz}

\author{Abderrahim Mesbah}
\address{Abderrahim Mesbah \newline
Beijing Institute of Mathematical Sciences and Applications, Beijing, China.}
\email{abderrahimmesbah@bimsa.cn, abderrahim.mesbah.math@gmail.com}

\date{December 13, 2026}

\begin{document}
\begin{abstract}
Thurston described complex projective structures on a closed surface $S$ via grafting, which gives a homeomorphism between the space $\mathcal{P}(S)$ of complex projective structures and the product $\mathcal{T}(S) \times \mathcal{ML}(S)$ of Teichmüller space and measured laminations. Fixing $X \in \mathcal{T}(S)$ and composing grafting with the forgetful map $\pi: \mathcal{P}(S) \to \mathcal{T}(S)$ yields the conformal grafting map $\mathcal{ML}(S) \to \mathcal{T}(S)$, which Dumas and Wolf showed to be a homeomorphism. We extend this picture from closed surfaces to the hyperbolic plane. We show that conformal grafting is proper, in a suitable sense, and surjective from bounded measured laminations on $\mathbb{H}^2$ onto the universal Teichmüller space. We deduce the same result for the quasi-conformal Teichmüller space of any complete infinite type hyperbolic surface without boundary and without cusps. Our proof relies on Bonsante and Benedetti's interpretation of grafting through the cosmological time of flat Lorentzian $3$-dimensional manifolds. We then obtain analogous results for smooth grafting, introduced by Bonsante, Mondello and Schlenker.
\end{abstract}

\maketitle

\section{Introduction}
A complex projective structure (or $\mathbb{CP}^1$ structure) on a surface $S$, is an atlas of charts taking values in $\mathbb{CP}^1$ with M\"obius transition maps. For a closed surface $S$ of genus $g\geq2$, we denote by $\mathcal{P}(S)$ the space of complex projective structures on $S$ up to isotopy, and by $\mathcal{T}(S)$ its Teichm\"uller space, namely, the space of complex structures (equivalently, hyperbolic metrics) on $S$ up to isotopy. Since M\"obius transformations are holomorphic, every complex projective structure induces a conformal structure, giving rise to a natural forgetful map $\pi:\mathcal{P}(S)\to\mathcal{T}(S)$.
\subsection{Conformal grafting}
\begin{figure}[htbp]
    \centering
    \includegraphics[width=0.8\textwidth]{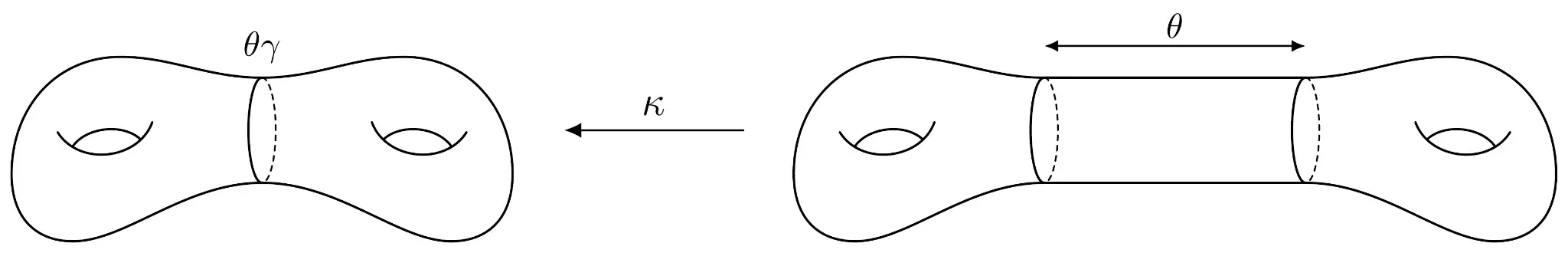}
    \caption{Grafting a surface along the lamination $\theta\gamma$ consists of replacing the geodesic leaf $\gamma$ by a flat cylinder of length $\theta$.}
    \label{figure-grafting-surface}
\end{figure}

A geometric description of $\mathcal{P}(S)$ is due to Thurston. In unpublished notes, he introduced a construction known as grafting, which makes use of measured laminations (see \cite{KT92, KP94}). To describe the grafting process, let us start with the simplest case by considering a hyperbolic metric $h\in\mathcal{T}(S)$ on $S$, a simple closed geodesic $\gamma$ on $(S,h)$, and a weight $\theta>0$ assigned to $\gamma$. The grafted surface along $\theta\gamma$, denoted by $\mathrm{Gr}_{\theta\gamma}(X)$, is obtained by cutting $(S,h)$ along $\gamma$ and inserting a flat cylinder $\gamma \times [0,\theta]$. The grafted surface $\mathrm{Gr}_{\theta\gamma}$ carries a natural complex projective structure, endowed with a projective metric, also called the Thurston metric. This metric agrees with $h$ on the hyperbolic pieces and with the flat metric on the inserted cylinder, and it is $C^{1,1}$ \cite{KT92,KP94} (see Figure \ref{figure-grafting-surface}). The same construction applies to any collection of disjoint weighted simple closed geodesics.\\
Thurston showed that grafting extends from weighted simple closed geodesics to the space of measured laminations on $S$, denoted by $\mathcal{ML}(S)$ (see Section \ref{section-grafting-descreption}). Moreover, he proved that the grafting map
\begin{equation}\label{equation-thurston-grafting}
\begin{aligned}
\mathrm{Gr}\colon \mathcal{ML}(S) \times \mathcal{T}(S)
    &\longrightarrow \mathcal{P}(S) \\
(\lambda,X) &\longmapsto \mathrm{Gr}_{\lambda}(X).
\end{aligned}
\end{equation}
is a homeomorphism.

\begin{figure}[htbp]
    \centering
    \includegraphics[width=0.9\textwidth]{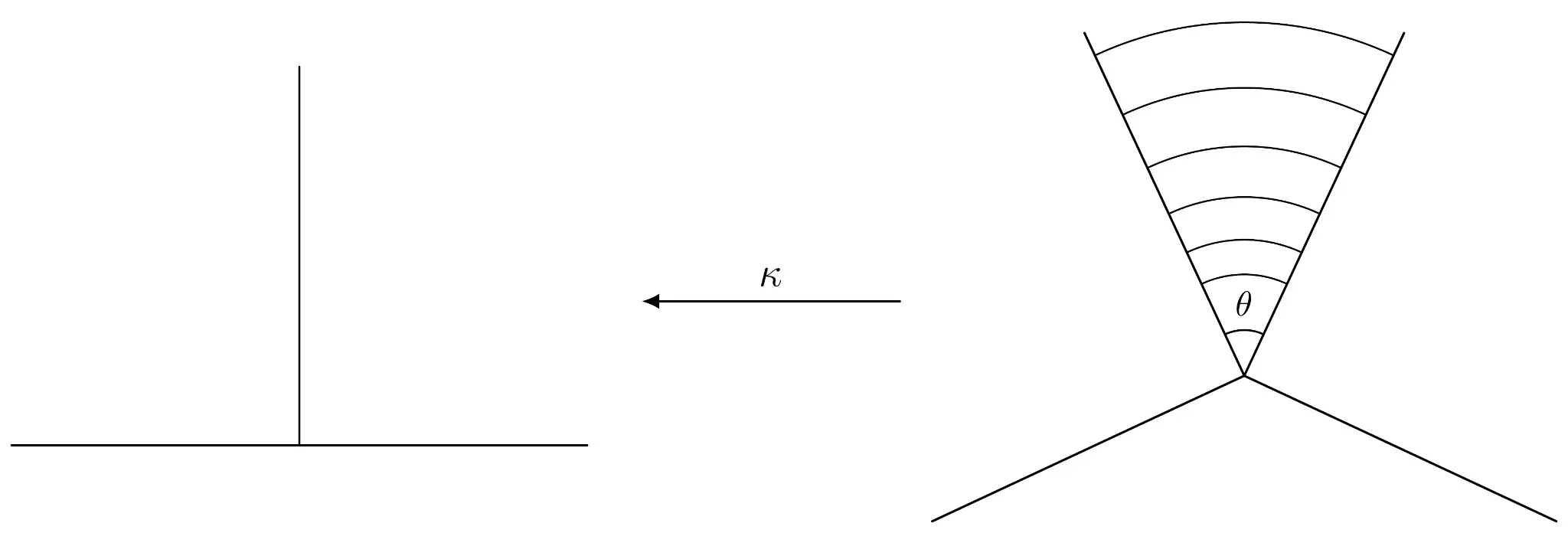}
    \caption{Grafting the hyperbolic plane along a geodesic $\gamma$ of weight $\theta$ means cutting along $\gamma$ and inserting a Euclidean strip of angle $\theta$. The angle $\theta$ can be any positive number. If $\theta > \pi$, the strip overlaps itself when drawn in $\mathbb{CP}^1$, so the grafted disc is multisheeted.}
    \label{figure-grafting-grafting}
\end{figure}

Subsequently, other authors extended Thurston's grafting homeomorphism theorem to more general classes of surfaces. In particular, Gupta and Mj \cite{Gupta} established a version for crowned hyperbolic surfaces, while Chen and Schlenker \cite{Chen-Schlenker} proved an analogous result for hyperbolic surfaces with cone singularities of angles less than $\pi$.\\
By composing the grafting map $\mathrm{Gr}$ with the forgetful map $\pi: \mathcal{P}(S) \to \mathcal{T}(S)$, we obtain the conformal grafting map $\mathrm{gr} = \pi \circ \mathrm{Gr}$. From that, we can fix one of the arguments, and we get two maps as follows. For each $X \in \mathcal{T}(S)$ we have the map $\mathrm{gr}_{\cdot}(X): \mathcal{ML}(S) \to \mathcal{T}(S)$, and for each $\lambda \in \mathcal{ML}(S)$ we have the map $\mathrm{gr}_{\lambda}(\cdot): \mathcal{T}(S) \to \mathcal{T}(S)$. Tanigawa \cite{Tanigawa1997} proved that both maps are proper. Later, Scannell and Wolf \cite{ScannellWolf2002} showed that $\mathrm{gr}_{\lambda}(\cdot)$ is a real-analytic diffeomorphism for every $\lambda \in \mathcal{ML}(S)$, and Dumas and Wolf \cite{DumasWolf2008} proved that $\mathrm{gr}_{\cdot}(X)$ is a homeomorphism for every $X \in \mathcal{T}(S)$.\\
However, unlike Thurston grafting \ref{equation-thurston-grafting}, these conformal grafting maps have not been studied further for non-closed surfaces. Our main goal in this paper is to extend the grafting map $gr_{\cdot}(X)$, studied by Dumas and Wolf \cite{DumasWolf2008} for closed surfaces, to the hyperbolic plane $\mathbb{H}^2$.\\
Roughly speaking, as in the case of closed surfaces, grafting the hyperbolic plane along a measured lamination consists of cutting the disc along its leaves and inserting flat strips whose widths are prescribed by the transverse measure (see Figure \ref{figure-grafting-grafting}). For finitely many weighted leaves, this yields a decomposition of the grafted disc into hyperbolic pieces and flat strips, each inserted in place of the corresponding leaf, this construction extends to general measured laminations by approximation. In Section \ref{section-grafting-descreption}, we will describe the grafting of the hyperbolic plane $\mathbb{H}^2$ along a measured lamination $\lambda$. The work of Epstein and Marden \cite{EpsteinMarden1987} on pleated surfaces associates to every measured lamination a complex projective structure of hyperbolic type (see Section \ref{subsection-the-grafted-disc}) on $\mathbb{D}$. That correspondence is called grafting the disc $\D$ along the given measured lamination $\lambda$. We denote the grafted disc along a measured lamination $\lambda$ by $Y_{\lambda}$.\\
There is a natural projection map from the grafted disc to $\mathbb{H}^2$, denoted by $\kappa$ throughout this paper, and we call it the retraction map. The retraction map 
\begin{equation}\label{retraction map}
\kappa: Y_{\lambda} \to \mathbb{H}^2,
\end{equation}
projects the grafted disc $Y_{\lambda}$ onto $\mathbb{H}^2$ (see Figure \ref{figure-grafting-grafting}). It is the identity on the hyperbolic parts and collapses each inserted flat strip onto the corresponding geodesic leaf of the measured lamination along which we graft (see Definition \ref{def-the-retraction-map}).

A priori, there is no guarantee that $Y_{\lambda}$ is conformally equivalent to the unit disc $\mathbb{D}$. We show that this is the case when the measured lamination $\lambda$ is bounded. Before introducing the conformal grafting map on $\mathbb{H}^2$, we establish the following proposition, which provides the necessary framework.
\begin{proposition}
Let $\lambda$ be a bounded measured lamination on $\mathbb{H}^2$, let
$Y_\lambda$ be the disc obtained by grafting $\mathbb{H}^2$ along $\lambda$,
and let $\kappa_\lambda\colon Y_\lambda\to\mathbb{H}^2$ be the retraction map.\\
Then $Y_\lambda$ is conformally equivalent to the unit disc $\mathbb{D}$.
Moreover, when $Y_\lambda$ is equipped with the complete hyperbolic metric in
its conformal class, the map $\kappa_\lambda: Y_{\lambda} \to \mathbb{H}^2$ is a quasi-isometry, with
constants depending only on the Thurston norm $\|\lambda\|_{\mathrm{Th}}$.
\end{proposition}
In view of the preceding proposition, and following a suitable reformulation of Schlenker's question \cite[Question 5.1]{Schlenker2024Weyl}, we now introduce the grafting map $\mathrm{gr}: \mathcal{ML}_b(\mathbb{H}^2)\to\mathcal{T}_1$, where $\mathcal{ML}_b(\mathbb{H}^2)$ denotes the space of bounded measured laminations on $\mathbb{H}^2$, and $\mathcal{T}_1$ denotes the universal Teichmüller space.
\begin{definition}
The conformal grafting map is defined by,
\begin{align*}
  gr:\mathcal{ML}_b(\mathbb{H}^2) &\to \mathcal{T}_1\\
  \lambda &\mapsto f_{\lambda}.
\end{align*}
where $f_{\lambda}$ is the quasi-symmetric boundary extension of $\kappa_{\lambda}:Y_{\lambda}\to\mathbb{H}^2$, after choosing a conformal uniformization of $Y_{\lambda}$ such that $f_{\lambda}(i)=i$ for every $i\in\{0,1,\infty\}$.
\end{definition}
This construction extends the conformal grafting map $gr_{\cdot}(X)$ studied by Dumas and Wolf \cite{DumasWolf2008} on closed surfaces. Indeed, suppose that $f : S^1 \to S^1$ is a normalized quasisymmetric homeomorphism equivariant with respect to two cocompact Fuchsian representations $\rho, \rho' : \pi_1(S) \to \mathrm{PSL}(2,\mathbb{R})$. Denote by $X_0 = \mathbb{H}^2/\rho$ and $Y_0 = \mathbb{H}^2/\rho'$ the corresponding hyperbolic metrics on $S$. The theorem of Dumas and Wolf then gives a unique measured lamination $\lambda \in \mathcal{ML}(S)$ such that $gr_{\lambda}(X_0) = Y_0$. Then there is a unique $\rho$-invariant measured lamination $\tilde\lambda \in \mathcal{ML}_b(\mathbb{H}^2)$ (the lift of $\lambda$) such that $gr(\tilde\lambda) = f$. However, uniqueness among all bounded measured laminations is not yet established.\\
Our Main theorem is showing that $gr:\mathcal{ML}_b(\mathbb{H}^2) \to \mathcal{T}_1$ is surjective.
\begin{theorem}
The grafting map
\[
\begin{aligned}
gr:\mathcal{ML}_b(\mathbb{H}^2)&\longrightarrow\mathcal{T}_1,\\
\lambda&\longmapsto f_{\lambda}
\end{aligned}
\]
is surjective.
\end{theorem}
This theorem establishes the existence part of Schlenker's question \cite[Question 5.1]{Schlenker2024Weyl}, after a suitable reformulation.\\
Our proof relies on an approximation by quasi-symmetric maps that are equivariant with respect to cocompact Fuchsian groups, together with the main theorem of Dumas and Wolf \cite{DumasWolf2008}, which shows that such maps lie in the image of $\mathrm{gr}$. To carry out this proof, we first show that $gr: \mathcal{ML}_b(\lambda) \to \mathcal{T}_1$ is continuous in the following sense. 
\begin{proposition}
Let $\lambda_n$ be a sequence of $C$-bounded measured laminations on $\mathbb{H}^2$ converging in the weak$^*$ topology to a $C$-bounded measured lamination $\lambda$. Then $f_{\lambda_n}=gr(\lambda_n)$ converges to $f_{\lambda}=gr(\lambda)$ in the $C^0$ topology of $S^1$. Here, a lamination is $C$-bounded if its Thurston norm satisfies $\|\lambda\|_{\mathrm{Th}} \le C$ (see Section \ref{subsection-measured-lamination}).
\end{proposition}
The proof of this proposition is based on showing that the normalized uniformizations of the grafted discs $Y_{\lambda_n}$ vary continuously with the measured lamination.\\
Later, the main step in proving the main theorem will be to show that $gr$ is proper in the following sense
\begin{proposition}
For every $k>1$, there exists $C>0$, that depends on $k$ only, such that for any $\lambda\in\mathcal{ML}_b(\mathbb{H}^2)$, if $f_\lambda=gr(\lambda)$ is $k$-quasi-symmetric, then $\lambda$ is $C$-bounded.
\end{proposition}
Properness in the closed surface case relies on Tanigawa's inequality \cite[Theorem 3.4]{Tanigawa1997}, which compares the energy of the unique harmonic map homotopic to the retraction map $\kappa:Gr_{\lambda}(X)\to X$ with the hyperbolic length $\ell_{\lambda}(X)$ of $\lambda$. However, this strategy does not apply directly in our setting, as the harmonic map has infinite total energy, and every nonzero measured lamination on $\mathbb{H}^2$ has infinite total hyperbolic length. We therefore follow a different strategy. In particular, our proof recovers Tanigawa's properness theorem \cite{Tanigawa1997} for the map $\mathrm{gr}_{\cdot}(X)\colon \mathcal{ML}(S) \to \mathcal{T}(S)$ on closed surfaces.\\
Our proof of properness is based on the interpretation of grafting as cosmological levels in the flat lorentzian 3 dimensional space as we will explain next.
\subsection{Lorentzian geometry and Teichm\"uller theory}
Low-dimensional Lorentzian geometry, and especially the study of Lorentzian manifolds of constant sectional curvature, has attracted growing interest since the end of the last century. A special class of Lorentzian manifolds, called globally hyperbolic manifolds, is of particular interest. Roughly speaking, a globally hyperbolic manifold is one that decomposes as a product of time and space\cite{Geroch1970}. Mess, in a seminal work \cite{Mess2007}, gave a full classification of globally hyperbolic manifolds homeomorphic to $S\times\mathbb{R}$ of curvature $k \in \{-1,0\}$, where $S$ is a closed surface of genus $g \geq 2$. Later, Scannell \cite{Scannell} treated the case $k=1$, that is, de Sitter geometry. In each of the three cases, the deformation space of maximal globally hyperbolic manifolds homeomorphic to $S\times\mathbb{R}$, is homeomorphic to $\mathcal{ML}(S)\times\mathcal{T}(S)$. In this paper, we are interested in the case $k = 0$, where the model space is Minkowski space, also called the flat Lorentzian space. An important tool for understanding flat globally hyperbolic manifolds is the cosmological time. It was first used in this context by Benedetti and Guadagnini \cite{BenedettiGuadagnini2001} and later developed by Benedetti and Bonsante \cite{BenedettiBonsante2009}.
A key fact is that the levels of the cosmological time are obtained by grafting a hyperbolic surface $X \in \mathcal{T}(S)$ along a measured lamination $\lambda \in \mathcal{ML}(S)$. Moreover, the parameters $(X,\lambda)$ are closely related to Mess's parameterization. Another important time function is the CMC time. Thanks to the work of Andersson, Barbot, Béguin and Zeghib \cite{BBZ03,BBZ07,ABBZ12}, we know that such a function exists and that its levels are surfaces of constant mean curvature. Moreover, the work of Belraouti \cite{Belraouti2017} shows that the Teichmüller distance between the conformal structures induced on the cosmological levels and on the CMC levels is bounded.\\
By the seminal work of Mess \cite{Mess2007} and of Benedetti and Bonsante \cite{BenedettiBonsante2009}, every affine deformation of a cocompact Fuchsian group acts properly discontinuously on a unique (up to time orientation) domain of dependence $D$ (see Section \ref{subsection-domain-of-dependence}), and the quotient is a globally hyperbolic flat manifold. Conversely, every such manifold arises in this way. Later, domains of dependence were studied in their own right \cite{BonsanteSeppi2017,BonsanteSeppiSmillie2023}. A Minkowski domain of dependence is always dual to a measured lamination $\lambda$ on $\mathbb{H}^2$. Such a domain is foliated by cosmological time levels \cite{BenedettiBonsante2009}, and also by CMC surfaces \cite{BonsanteSeppiSmillie2023}. Moreover, the level at time $1$ is isometric to the grafted disc $Y_{\lambda}$ endowed with its Thurston metric. This surface has a natural Gauss map to $\mathbb{H}^2$, which coincides with the retraction map $\kappa$ defined above in \ref{retraction map}. To prove the properness of $\mathrm{gr}$, we compare the CMC and cosmological levels using Belraouti's estimates \cite{Belraouti2017}. Then we apply Markovi\'c's estimates \cite{Markovic2017} to the harmonic Gauss map of the $1$-CMC surface, Wan's formulas \cite{Wan1992}, and \cite[Proposition 5.7]{BonsanteSeppi2017} to bound $\lambda$ in terms of $k$ only.\\
The relation between grafting and cosmological time levels in Minkowski domains of dependence gives the following equivalent formulation of the preceding results.
\begin{theorem}\label{theorem-minkowski-equivalent}
The following statements hold.
\begin{enumerate}
\item Let $D \subset \mathbb{R}^{2,1}$ be a domain of dependence with dual measured lamination $\lambda \in \mathcal{ML}_b(\mathbb{H}^2)$. Then, for every $t > 0$, the unit normal map of the cosmological level $T_{\cos}^{-1}(t)$ extends, after a normalized conformal uniformization of this level, to the quasi-symmetric homeomorphism $f_{\lambda/t}$ of $S^1$.
\item Conversely, for every quasi-symmetric homeomorphism $f: S^1 \to S^1$, there exists a domain of dependence $D \subset \mathbb{R}^{2,1}$ such that, after conformal uniformization of $T_{\cos}^{-1}(1)$, the boundary extension of its unit normal map is equal to $f$ up to postcomposition by an element of $\mathrm{PSL}_2(\mathbb{R})$.
\end{enumerate}
\end{theorem}
\subsection{Smooth grafting}
An extension of grafting, called smooth grafting, was introduced and studied by Bonsante, Mondello, and Schlenker \cite{BonsanteMondelloSchlenker2013,BonsanteMondelloSchlenker2015}. They showed that, for every $s>0$, there is a map $Sgr_s:\mathcal{T}(S)\times\mathcal{T}(S)\to\mathcal{P}(S)$, called smooth grafting, which is a homeomorphism. Moreover, composing smooth grafting with the landslide flow, also studied by the same authors, yields the complex landslide flow. For fixed $(h,h^*)$, this is a holomorphic map $\mathbb{H}^2 \to\mathcal{P}(S)$ whose restriction to the imaginary axis is $s\mapsto Sgr_s(h,h^*)$ \cite[Theorem 5.1]{BonsanteMondelloSchlenker2013}, and which extends McMullen's complex earthquakes \cite{McMullen1998}. Another important feature is that smooth grafting converges to grafting in a suitable sense.\\
The construction given by Bonsante, Mondello, and Schlenker relies on a theorem proved independently by Labourie \cite{labourieMinimalLagrangian1992} and Schoen \cite{schoenMinimalLagrangian1993}. That theorem shows that for any two hyperbolic metrics $h,h^*\in\mathcal{T}(S)$ on a closed surface $S$ of genus $g\geq2$, there exists a unique minimal Lagrangian diffeomorphism (see Section \ref{subsection-minimal-lagrangian}) $m:(S,h)\to(S,h^*)$ homotopic to the identity (see Section \ref{subsection-minimal-lagrangian}). A feature of $m$ is the existence of an operator $b:TS\to TS$, called the Labourie operator, such that $m^*(h^*)=h(b\cdot,b\cdot)$. To define smooth grafting, fix $s>0$ and consider the metric $I_s=\cosh^2(\frac{s}{2})h$ and the operator $B_s=-\tanh(\frac{s}{2})b$. The fact that $I_s$ and $B_s$ satisfy the Gauss-Codazzi equations in $\mathbb{H}^3$ yields an immersed constant Gaussian curvature surface $\tilde{S} \to \mathbb{H}^3$. The Gauss map from that surface induces a complexe projective structure on $S$ (see Section \ref{section-smooth-grafting}). That structure is $SGr_s(h,h^*)$.\\
Composing the smooth grafting map with the forgetful map $\pi:\mathcal{P}(S)\to\mathcal{T}(S)$ and fixing $h\in\mathcal{T}(S)$ defines the conformal smooth grafting map,
\begin{definition}
    \begin{align*}
  sgr_s(h,\cdot):\mathcal{T}(S)&\to\mathcal{T}(S),\\
  h^*&\mapsto \pi(Sgr_s(h,h^*)).
\end{align*}
\end{definition}
Bonsante, Mondello, and Schlenker \cite{BonsanteMondelloSchlenker2015} showed that, for every $s>0$ and $h\in\mathcal{T}(S)$, the map $sgr_s(h,\cdot)$ is proper and surjective. Later, Schlenker \cite{Schlenker2026} extended these results to metrics of variable curvature and, in particular, proved that $sgr_s(h,\cdot)$ is injective.\\
Our aim in this paper is to extend $sgr_s(h,\cdot):\mathcal{T}(S)\to\mathcal{T}(S)$ to the universal Teichm\"uller space. We will use the fact that any quasi-symmetric map $f:S^1\to S^1$ extends to a quasi-conformal minimal Lagrangian diffeomorphism $m:\mathbb{H}^2\to\mathbb{H}^2$ (see Section \ref{subsection-minimal-lagrangian}). Keeping the same notation as above, this yields complex projective structure on $\D$, and therefore a conformal structure, which is compatible with the metric $I_s(E-B_s,E-B_s)$, where $E$ is the identity operator (see Section \ref{subsection-smooth-grafting-universal}). Since the eigenvalues of $b$ are bounded above and away from zero (see Section \ref{subsection-minimal-lagrangian}), the identity $id:(\D,I_s(E-B_s,E-B_s))\to(\D,I_s)$ is quasiconformal. Its boundary extension after uniformization allows us to define smooth grafting on the universal Teichm\"uller space. Therefore we introduce.
\begin{definition}
For $s > 0$, we define the smooth grafting map to be
\begin{align*}
\mathrm{sgr}_s\colon\mathcal{T}_1&\to\mathcal{T}_1\\
f&\mapsto f_s,
\end{align*}
where $f_s$ is the boundary extension of the identity map
$id:\big(\mathbb{D},\,I_s((E-B_s)\cdot,(E-B_s)\cdot)\big)\to(\mathbb{D},\,I_s),$
after uniformizing $(\mathbb{D},\,I_s(E-B_s,E-B_s))$ by a conformal map $u_s$ normalized so that $f_s(i) = i$ for any $i \in \{0,1,\infty\}$.
\end{definition}
This construction extends the conformal smooth grafting map of Bonsante, Mondello, and Schlenker \cite{BonsanteMondelloSchlenker2013,BonsanteMondelloSchlenker2015} to universal Teichm\"uller space. Indeed, fix $s>0$ and let $f'\in\mathcal{T}_1$ be equivariant with respect to two cocompact Fuchsian representations $\rho,\rho':\pi_1(S)\to\PSL(2,\R)$. Schlenker's theorem \cite[Corollary 1.7]{Schlenker2026} (with existence previously established in \cite{BonsanteMondelloSchlenker2015}) gives a unique $(\rho'',\rho)$-equivariant quasi-symmetric map $f\in\mathcal{T}_1$ satisfying $sgr_s(f)=f'$, where $\rho'':\pi_1(S)\to\PSL(2,\R)$ is a cocompact Fuchsian representation. However, uniqueness among all maps in $\mathcal{T}_1$ remains open.\\
Our main Theorem about smooth grafting is,
\begin{theorem}
For every $s>0$, the map $sgr_s:\mathcal{T}_1\to\mathcal{T}_1$ is surjective.
\end{theorem}
This theorem answers, after a suitable reformulation, the existence part of Schlenker's question \cite[Question $W^{\mathrm{imm}}_{\mathbb{H}^3}$, Section 1.6]{Schlenker2024Weyl} in the case of constant curvature $K\in(-1,0)$.\\
Our strategy is similar to the proof of the surjectivity of the conformal grafting map $\mathrm{gr}$ above. We first show that, for every $s>0$, the map $\mathrm{sgr}_s$ is proper in a suitable sense, and then we use an approximation by equivariant quasi-symmetric maps. The main step, is to establish properness in the sense of the following proposition.
\begin{proposition}\label{prop-sgr-proper}
Let $s>0$ and $k>1$. There exists $k'>1$, depending only on $s$ and $k$, such that for every $f\in\mathcal{T}_1$, if $f_s=\mathrm{sgr}_s(f)$ is $k$-quasi-symmetric, then $f$ is $k'$-quasi-symmetric.
\end{proposition}
To prove this, we use the notion of the center (see Definition \ref{def-center}) and follow a strategy similar to \cite[Section 6.2]{BonsanteMondelloSchlenker2015}. We decompose the identity map $id : (\mathbb{D}, I_s((E-B_s)\cdot,(E-B_s)\cdot)) \to (\mathbb{D}, I_s)$ as the composition of a uniformly quasi-conformal map and a harmonic map.Then, We apply Markovi\'c's estimates \cite{Markovic2017} to the harmonic map, whose boundary extension is quasi-symmetric with a constant depending only on $k$ and $s$. This shows that the Labourie operator $b$ is bounded in terms of $k$ only, which gives the bound $k'$.
\subsection{Applications to infinite-type surfaces}
A surface $S$ is of infinite topological type if its fundamental group $\pi_1(S)$ is not finitely generated. Such surfaces have a rich theory of their own. Richards \cite{Richards1963} gave a topological classification of such surfaces. Beyond topology, their geometry and Teichmüller theory have been studied by many authors, among them Alessandrini, Liu, Papadopoulos and Su \cite{PapadopoulosII,AlessandriniLiuPapadopoulosSu2012}, and Basmajian and Šarić \cite{BasmajianSaric2019}. Unlike closed surfaces, these surfaces can be associated with several Teichmüller spaces. Even when these Teichmüller spaces coincide as sets, they may still carry different topologies (see \cite{Shiga}). Among these different notions of Teichmüller space, the quasi-conformal Teichmüller space is of particular interest and it will be our object of study in this paper.
Let $S$ be a connected oriented surface of infinite topological type without boundary. In this paper we consider $X_0 = (S,h_0)$ to be a complete hyperbolic structure on $S$ without cusps. The quasi-conformal Teichmüller space $\mathcal{T}_{\mathrm{QC}}(X_0)$ consists of complete hyperbolic metrics $h$ on $S$ that are quasi-conformal to $X_0$, up to isotopy (see Section \ref{section-infinite-type}). Note that the surface $S$ can carry two complete hyperbolic metrics that are not quasi-conformal to each other \cite[Section 4]{PapadopoulosII}. Thus $\mathcal{T}_{\mathrm{QC}}(X_0)$ depends on the base point $X_0$.\\
In Section \ref{section-infinite-type}, after fixing a base point $X_0$ on $S$ as described above, we show that the conformal grafting map $\mathrm{gr}: \mathcal{ML}_b(\mathbb{H}^2) \to \mathcal{T}_1$ induces a conformal grafting map $\mathrm{gr}: \mathcal{ML}_b(X_0) \to \mathcal{T}_{QC}(X_0)$, where $\mathcal{ML}_b(X_0)$ is the space of bounded measured laminations on $X_0$ (see Section \ref{section-infinite-type}). Our main theorem in this sections is,
\begin{theorem}
Let $X_0$ be an infinite type complete hyperbolic surface without boundary and without cusps. Then the conformal grafting map $\mathrm{gr}_{\cdot}(X_0):\mathcal{ML}_b(X_0) \to \mathcal{T}_{QC}(X_0)$ is surjective. Moreover, for every $X \in \mathcal{T}_{QC}(X_0)$, there exists a $C$-bounded measured lamination $\lambda \in \mathcal{ML}_b(X_0)$ with $\mathrm{gr}_\lambda(X_0) = X$, where $C$ depends only on the Teichmüller distance $d_{\mathcal{T}}(X_0,X)$ between $X_0$ and $X$.
\end{theorem}
Our proof is based on the following observation. Write $X_0 = \mathbb{H}^2/\Gamma$ and $X = \mathbb{H}^2/\Gamma_X$, where $\Gamma$ and $\Gamma_X$ are Fuchsian groups. Then $X_0$ and $X$ are quasi-conformally equivalent if and only if there exists a $(\Gamma,\Gamma_X)$-equivariant quasi-symmetric homeomorphism $f: S^1 \to S^1$. Then, We show the following lemma.
\begin{lemma}
Let $X_0 = \mathbb{H}^2/\Gamma$ be a complete hyperbolic surface without boundary and without cusps, let $X = \mathbb{H}^2/\Gamma_X \in \mathcal{T}_{QC}(X_0)$, and let $f: S^1 \to S^1$ be a $(\Gamma,\Gamma_X)$-equivariant quasi-symmetric homeomorphism. Then there exist cocompact Fuchsian groups $\Gamma_n$ and $\Gamma'_n$, and uniformly quasi-symmetric homeomorphisms $f_n: S^1 \to S^1$ which are $(\Gamma_n,\Gamma'_n)$-equivariant, such that $\Gamma_n$ converges geometrically to $\Gamma$ and $f_n$ converge to $f$ uniformly on $S^1$.
\end{lemma}
Therefore, we follow a strategy similar to the proof of the surjectivity of $\mathrm{gr}$ on the hyperbolic plane. The previous lemma ensures that the resulting lamination $\tilde\lambda$ such that $gr(\tilde \lambda) = f$ is $\Gamma$-invariant, then it descends to a measured lamination $\lambda$ on $X_0$ that realizes $X$ as the grafting of $X_0$ along $\lambda$.\\
A natural question is whether the conformal grafting map $\mathrm{gr}$ is injective.
\begin{question}\label{question-grafting-injective}
Is the map $\mathrm{gr}\colon \mathcal{ML}_b(X_0) \to \mathcal{T}_{QC}(X_0)$ injective?
\end{question}
An important remark concerning this question is the following. If the Fuchsian group $\Gamma$ with $X_0 = \mathbb{H}^2/\Gamma$ is not of the first kind (that is, its limit set is different from $S^1$), then there may be two different $(\Gamma,\Gamma_X)$-equivariant quasi-symmetric maps (where $X = \mathbb{H}^2/\Gamma_X$). From our construction, this would give two different measured laminations whose grafting of $X_0$ gives $X$. However, we expect the answer to the question to be positive whenever $\Gamma$ is of the first kind.\\
Finally, we show that for every $s > 0$ and every complete hyperbolic surface $X_0$ of the first kind, without boundary and without cusps, the conformal smooth grafting map extends to a map $\mathrm{sgr}_s(X_0,\cdot)\colon\allowbreak \mathcal{T}_{QC}(X_0) \to \mathcal{T}_{QC}(X_0)$. Furthermore, we prove the following theorem.
\begin{theorem}
Let $s >0$. The conformal smooth grafting map
$$
sgr_s(X_0,\cdot): \mathcal{T}_{QC}(X_0)
\to \mathcal{T}_{QC}(X_0)
$$
is surjective. Moreover, for every $K>0$, there exists $K'>0$ depending on $K$ and $s$ only,
such that, whenever $X=sgr_s(X_0,Y)$ and
$d_{\mathcal{T}}(X_0,X)<K$, we have
$d_{\mathcal{T}}(X_0,Y)<K'$.
\end{theorem}
A natural question is whether uniqueness also holds.
\begin{question}
Let $s>0$. Is the map
$$
sgr_s(X_0,\cdot)\colon \mathcal{T}_{QC}(X_0)
\longrightarrow \mathcal{T}_{QC}(X_0)
$$
injective?
\end{question}

\subsection{Outline of the paper}
In Section~\ref{sec-prelim}, we recall the necessary background on quasi-isometries, quasi-conformal maps, quasi-symmetric maps, the universal Teichmüller space, harmonic maps, minimal Lagrangian maps, fundamental forms and the shape operator, and finally measured laminations. In Section~\ref{section-grafting-descreption}, we introduce the grafted disc. In Subsection \ref{subsection-the-grafted-disc}, we explain the correspondence between complex projective structures on the disc and measured laminations on $\mathbb{H}^2$ via grafting. In Subsection \ref{subsection-grafting-along-bounded}, we focus on grafting along bounded measured laminations. In particular, we show that the complex projective structures corresponding to bounded measured laminations are conformally equivalent to the disc $\mathbb{D}$, and we introduce the grafting map $gr$ from bounded measured laminations to the universal Teichmüller space. In Subsection \ref{subsection-grafting-continous}, we show that $gr$ is continuous in the sense of Proposition \ref{prop-graf-is-continous}. In Section \ref{section-cosmological-flow}, we introduce Minkowski space and the cosmological time. First, in Subsection \ref{sub-geometry-of-minkowski}, we recall the basic geometry of Minkowski space $\mathbb{R}^{2,1}$. Then, in Subsection \ref{subsection-domain-of-dependence}, we recall the definition of a domain of dependence and some basic facts about it. Later, in Subsection \ref{subsection-initial-singularity}, we define the initial singularity, and from it the cosmological Gauss map and the cosmological time. Next, in Subsection \ref{subsection-cosmological-levels}, we explain how the cosmological time foliates a domain of dependence by $C^{1,1}$ surfaces, and how these surfaces relate to grafting. Finally, in Subsection \ref{subsection-cmc-surfaces}, we explain that a domain of dependence is also foliated by constant mean curvature surfaces, and how we use these surfaces in the proof of properness. In Section \ref{section-gr-proper}, we prove Proposition \ref{prop-grafting-is-proper}. The proof is based on a comparison between the interpretation of grafting as cosmological levels and the CMC surfaces. In Section~\ref{sec-main}, we prove the surjectivity of $\mathrm{gr}$. In Section~\ref{section-smooth-grafting}, we recall the smooth grafting introduced by Bonsante, Mondello and Schlenker \cite{BonsanteMondelloSchlenker2013,BonsanteMondelloSchlenker2015}. We first recall its definition and some basic facts about it. Later, in Subsection \ref{subsection-smooth-grafting-universal}, we introduce an extension of the conformal smooth grafting to the universal Teichmüller space. We explain the construction and introduce the map $sgr_s : \mathcal{T}_1 \to \mathcal{T}_1$. Next, in Subsection \ref{subsection-smooth-grafting-continous}, we show that $sgr_s$ is continuous in the sense of Proposition \ref{prop-smooth-grafting-continous}. Then, in Subsection \ref{subsection-smooth-grafting-is-proper}, we show that $sgr_s$ is proper in the sense of Proposition \ref{prop-smooth-grafting-proper}. Finally, in Subsection \ref{subsection-smooth-grafting-main-theorem}, we show that $sgr_s$ is surjective. In Section \ref{section-infinite-type}, we introduce grafting and smooth grafting on complete hyperbolic infinite type surfaces without cusps and without boundary. We first recall some basic facts about infinite type surfaces, and then the quasi-conformal Teichmüller space. Later, in Subsection \ref{subsection-approximation-infinite-type-by-compact}, we show an approximation by cocompact surfaces. In particular, we show that the Fuchsian representation of such an infinite type surface is the geometric limit of cocompact Fuchsian representations. Then, in Subsection \ref{subsection-conformal-grafting-on-infinite-type}, we show that conformal grafting induces a map from the bounded measured laminations of the surface to its quasi-conformal Teichmüller space, and that this map is surjective. Finally, in Subsection \ref{subsection-smooth-grafting-infinite-type}, we show that smooth grafting induces a map from the quasi-conformal Teichmüller space of the infinite type surface to itself, and that this map is surjective.
\subsection{Acknowledgment}
The second author would like to express his sincere gratitude to Jean-Marc Schlenker for his invaluable insights, for many stimulating discussions, and for the email exchanges they had during the course of this work. He is also deeply thankful to Farid Diaf for his valuable comments on the paper, especially on the introduction, which helped shape it into its present form. Finally, he thanks Diptaishik Choudhury,
Qiyu Chen, and Youliang Zhong for discussions about this project.
\subsection{AI disclosure}
AI was used in the specific part of the proof of Lemma \ref{lemma-uniformizations-converge} showing that $v$ is a homeomorphism via invariance of domain. AI tools were also used for reference searches, for polishing the figures (which were originally drawn by hand), and for polishing the text of the paper. All other mathematical statements and proofs originate from the authors, who take full responsibility for them.
\section{Preliminaries}\label{sec-prelim}
\subsection{Quasi-isometries} For more details see \cite{FletcherMarkovic2007}
Let $(X,d_X)$ and $(Y,d_Y)$ be two metric spaces, and let $A\geq1$ and $B\geq0$. A map $F:X\to Y$ is called an $(A,B)$-quasi-isometric embedding if, for every $x_1,x_2\in X$,
$$
\frac{1}{A}d_X(x_1,x_2)-B
\leq d_Y(F(x_1),F(x_2))
\leq A d_X(x_1,x_2)+B.
$$
A map is called a quasi-isometric embedding if it is an $(A,B)$-quasi-isometric embedding for some $A\geq1$ and $B\geq0$. It is called a quasi-isometry if, in addition, there exists $C\geq0$ such that every point of $Y$ lies within distance $C$ of $F(X)$.\\
If $X$ and $Y$ are proper geodesic Gromov-hyperbolic spaces, then every quasi-isometric embedding $F:X\to Y$ induces a unique boundary embedding $\partial F:\partial_{\infty}X\to\partial_{\infty}Y$, where $\partial_{\infty}X$ and $\partial_{\infty}Y$ denote their ideal boundaries. If $F$ is a quasi-isometry, then $\partial F$ is a homeomorphism and is quasisymmetric with respect to visual metrics on the boundaries. We will discuss quasisymmetric maps and their properties in the following sections.\\
We will use the following lemma though the paper
\begin{lemma}[{\cite[Lemma 4.9]{BDMS21}}]\label{lemma-normalized-quasi-isometries}
Let $F_n:\mathbb H^2\to\mathbb H^2$ be a sequence of uniformly quasi-isometric embeddings. Assume that their boundary extensions fix
$\{0,1,\infty\}$. Then, after passing to a subsequence, $F_n$ converges pointwise to a quasi-isometric embedding $F$ with the same quasi-isometric constants.
\end{lemma}

\subsection{Quasi-conformal maps}For more details, see \cite{LehtoVirtanen1973,FletcherMarkovic2007, Hubbard1981}.
Let $X$ and $Y$ be two quasi-conformal maps that are not necessarily compact. Let $F: X \to Y$ be homeomorphism that preserve orientation and differentiable in the $W^{2,1}$ snese. The beltrami differential of $F$, denoted by $F$ is defined by the equation $\bar\partial F = \mu(F) \partial F$. The map $F$ is said to be quasi-conformal if there is a $k <1$ such that $\mu(F) <k< 1$. Equivalently, the dilatation number $K(F) = \frac{1+|\mu|_{\infty}}{1-|\mu|_{\infty}}$ is bounded by $K > 1$. One feature of quasi-conformal maps, is that they always extend to $S^1$, precisely,
\begin{proposition}
Any quasi-conformal homeomorphism $F: \mathbb{H}^2 \to \mathbb{H}^2$ extends continously to a homeomorphism $f: \partial_{\infty}\mathbb{H}^2 \to \partial_{\infty}\mathbb{H}^2$.
\end{proposition}
We will show later that such homeomorphisms are called quasi-symmetric maps.\\
A quasiconformal homeomorphism $F:\mathbb{H}^2\to\mathbb{H}^2$ is said to be normalized if its boundary extension fixes $\{0,1,\infty\}$. For each fixed $K>1$, normalized $K$-quasiconformal maps satisfy the following compactness property.
\begin{proposition}\cite[Section 4]{Hubbard1981}\label{prop-compactness-of-quasi-conformal}
Every sequence of normalized $K$-quasiconformal homeomorphisms $F_n:\mathbb{H}^2\to\mathbb{H}^2$ admits a subsequence converging uniformly on compact subsets to a normalized $K$-quasiconformal homeomorphism $F:\mathbb{H}^2\to\mathbb{H}^2$. Moreover, the boundary extensions of this subsequence converge uniformly on $\partial_\infty\mathbb{H}^2$ to $\partial_\infty F$.
\end{proposition}
\subsection{Quasi-symmetric maps}
For more details see \cite{FletcherMarkovic2007, Hubbard1981, LehtoVirtanen1973}. Recall that we identify $\partial_\infty\mathbb{H}^2$ with $S^1$ and $\mathbb{RP}^1 = \R \cup \{\infty\}$. Let $a,b,c,d\in S^1$ be four distinct points in cyclic order. We define their cross-ratio by
$$
\operatorname{cr}(a,b,c,d):=\frac{(b-a)(d-c)}{(c-b)(d-a)}.
$$
We say that an orientation-preserving circle homeomorphism $f:S^1\to S^1$ is $k$-quasi-symmetric, for $k\geq1$, if for $(a,b,c,d)$ satisfying $cr(a,b,c,d) = 1$,
$$
\frac{1}{k}\leq\operatorname{cr}(f(a),f(b),f(c),f(d))\leq k.
$$
We call $f$ quasi-symmetric if this holds for some $k$.\\
The following two criteria relates quasi-symmetric maps with quasi-isometries of $\mathbb{H}^2$.
\begin{proposition}
An orientation-preserving homeomorphism $f:S^1\to S^1$ is quasi-symmetric if and only if it is the boundary extension of a quasi-isometric embedding $F:\mathbb{H}^2\to\mathbb{H}^2$.
\end{proposition}
Similarly, the following proposition relates quasi-symmetric maps with quasi-conformal maps of $\mathbb{H}^2$
\begin{proposition}
An orientation-preserving homeomorphism $f:S^1\to S^1$ is quasi-symmetric if and only if it is the boundary extension of a quasiconformal homeomorphism $F:\mathbb{H}^2\to\mathbb{H}^2$.
\end{proposition}
In both statements, the extension constants can be chosen to depend only on the quasisymmetry constant, and conversely.\\
For two representations $\rho_1,\rho_2:\pi_1(S)\to\PSL(2,\R)$, we say that a quasi-symmetric map $f:\partial_\infty\mathbb{H}^2\to\partial_\infty\mathbb{H}^2$ is $(\rho_1,\rho_2)$-equivariant if
$$
\rho_1(\gamma)f(x)=f(\rho_2(\gamma)x)
$$
for every $\gamma\in\pi_1(S)$ and $x\in\partial_\infty\mathbb{H}^2$. When $\rho_1,\rho_2$ are Fuchsian representations, there is a unique such quasi-symmetric map.\\
We say that a quasi-symmetric homeomorphism $f : S^1 \to S^1$ is normalized if it fixes $0$, $1$ and $\infty$, that is, $f(i) = i$ for all $i \in \{0,1,\infty\}$. Throughout our paper, we will use the fact that equivariant quasi-symmetric maps are dense in the space of quasi-symmetric maps for the $C^0$ topology on $S^1$, as the following proposition states.
\begin{proposition}{\cite[Proposition 9.1]{BDMS21}}\label{prop-dense-equivariant}
Every normalized quasi-symmetric map $f:S^1\to S^1$ is the uniform limit of a sequence of normalized, uniformly quasi-symmetric maps $f_n$. For each $n$, the map $f_n$ is equivariant with respect to two cocompact Fuchsian representations of $\pi_1(S_n)$, where $S_n$ is a closed oriented surface of genus at least two.
\end{proposition}
\subsection{The universal Teichm\"uller space}\label{subsection-universal-teichmuller-space}
Let $\mathcal{QS}(\partial_\infty\mathbb{H}^2)$ denote the group of orientation-preserving quasisymmetric homeomorphisms of $\partial_\infty\mathbb{H}^2$. The group $\PSL(2,\R)$ acts on this space by postcomposition. The universal Teichm\"uller space is the quotient
$$
\mathcal{T}_1:=\PSL(2,\R)\backslash\mathcal{QS}(\partial_\infty\mathbb{H}^2).
$$
Identifying $\partial_\infty\mathbb{H}^2$ with $\R\cup\{\infty\}$, every equivalence class contains a unique representative fixing $0$, $1$, and $\infty$, since an orientation-preserving M\"obius transformation is uniquely determined by its action on three distinct points. We therefore identify $\mathcal{T}_1$ with the space of normalized quasisymmetric homeomorphisms.\\
The Teichmüller space $\mathcal{T}(S)$ of a closed oriented surface $S$ of genus $g \geq 2$ embeds into $\mathcal{T}_1$. Indeed, fix $X_0 = (S,h_0) \in \mathcal{T}(S)$ and write $X_0 = \mathbb{H}^2/\Gamma_0$, where $\Gamma_0$ is a Fuchsian group. For $X = (S,h) \in \mathcal{T}(S)$, write $X = \mathbb{H}^2/\Gamma$, where $\Gamma$ is Fuchsian group. Later consider the identity map $\mathrm{id} : X_0 \to X$. Since $S$ is compact, this map is quasi-conformal. Let $\widetilde{F} : \mathbb{H}^2 \to \mathbb{H}^2$ be its lift with respect to the identifications $X_0 = \mathbb{H}^2/\Gamma_0$ and $X = \mathbb{H}^2/\Gamma$. Being a lift of a quasi-conformal map, $\widetilde{F}$ is quasi-conformal, so it extends to a quasi-symmetric homeomorphism $\partial_\infty \widetilde{F} : \partial_\infty \mathbb{H}^2 \to \partial_\infty \mathbb{H}^2$.\\
Changing $X_0$ or $Y$ by isotopy, changes $\partial\tilde F$ by postcomposition with a M\"obius transformation. This yields, for any fixed base point $X_0$, a well-defined map $\mathcal{T}(S)\to\mathcal{T}_1$. This map is an embedding. The embedding property follows from the fact that for any two cocompact Fuchsian representations $\rho_1,\rho_2$, there is a unique quasisymmetric map that is $(\rho_1,\rho_2)$-equivariant. Consequently, if $f\in\mathcal{T}_1$ is obtained by our construction, then it comes from at most one $Y\in\mathcal{T}(S)$.
\subsection{Harmonic maps}\label{subsection-harmonic-map}
In this subsection, we use the disc model of the hyperbolic plane. Denote the hyperbolic density by
$$
\rho(z)=\frac{2}{1-|z|^2},\qquad z\in\mathbb{D}.
$$
\begin{definition}
Let $H:\mathbb{D}\to\mathbb{H}^2$ be a $C^2$ map. We say that $H$ is harmonic if
$$
H_{z\bar z}+2\left(\frac{\rho_z}{\rho}\circ H\right)H_zH_{\bar z}=0.
$$
\end{definition}
Schoen conjectured that every quasi-symmetric map admits a unique harmonic quasiconformal extension. Li and Tam \cite{LiTam1993} proved uniqueness, while Markovi\'c \cite{Markovic2017} later proved existence and properness of the harmonic extension map, as stated in the following theorem.
\begin{theorem}
Let $f:S^1\to S^1$ be a $k$-quasi-symmetric homeomorphism. Then $f$ admits a unique harmonic quasiconformal extension $H:\mathbb{H}^2\to\mathbb{H}^2$. Moreover, $H$ is $K$-quasiconformal, where $K$ depends only on $k$.
\end{theorem}
\subsection{Minimal Lagrangian maps}\label{subsection-minimal-lagrangian}
Let $X$ and $Y$ be two complete hyperbolic surfaces.
\begin{definition}
A diffeomorphism $F:X\to Y$ is called minimal Lagrangian if it is area-preserving and its graph is a minimal surface in $X\times Y$, equipped with the product metric.
\end{definition}
It was shown by Schoen \cite{schoenMinimalLagrangian1993} and Labourie \cite{labourieMinimalLagrangian1992}, independently, that any orientation-preserving diffeomorphism between closed hyperbolic surfaces can be deformed to a minimal Lagrangian diffeomorphism. Precisely,
\begin{theorem}\cite{schoenMinimalLagrangian1993}\cite{labourieMinimalLagrangian1992}
Let $S$ be a closed surface, and let $h,g \in \mathcal{T}(S)$ be hyperbolic metrics.
There is a unique minimal Lagrangian diffeomorphism $m:(S,h) \to (S,g)$ which is isotopic to the identity.
\end{theorem}
Later, Bonsante and Schlenker \cite{bonsanteSchlenkerMinimalLagrangian2010} extended this theorem to the universal cover.
\begin{theorem}\cite[Theorem 1.4]{bonsanteSchlenkerMinimalLagrangian2010}
Let $f:S^1 \to S^1$ be an orientation-preserving $k$-quasi-symmetric homeomorphism. There exists a unique quasi-conformal minimal Lagrangian diffeomorphism $m:\mathbb{H}^2 \to \mathbb{H}^2$ which extends continuously to $f$ on $S^1$. Moreover, $m$ is $K$-quasi-conformal for some $K>1$ depending only on $k$.
\end{theorem}
Denote the hyperbolic metrics on $X$ and $Y$ by $h$ and $g$, respectively. The fact that an orientation-preserving diffeomorphism $m:(X,h)\to(Y,g)$ is minimal Lagrangian is equivalent (see \cite[Section 2.2.2]{BonsanteMondelloSchlenker2013} for more details) to the existence of a positive definite, $h$-self-adjoint operator $b:TX\to TX$, with $\det b=1$, such that
\[
m^*g=h(b\cdot,b\cdot)
\qquad\text{and}\qquad
d^{\nabla^h}b=0,
\]
where $\nabla^h$ is the Levi-Civita connection of $(X,h)$ and $d^{\nabla^h}b$ is defined by
\[
(d^{\nabla^h}b)(x,y)
=\nabla^h_x(by)-\nabla^h_y(bx)-b([x,y])
\]
for all vector fields $x,y$ on $X$.\\
Such an operator $b$ is called a Labourie operator. The eigenvalues of the Labourie operator $b$ of the minimal Lagrangian extension of $f$ are bounded above and below in terms of the quasi-symmetry constant of $f$. Conversely, these eigenvalue bounds control the quasi-symmetric constant of $f$. More precisely,
\begin{proposition}\cite{bonsanteSchlenkerMinimalLagrangian2010}
Let $f$ be a $k$-quasi-symmetric homeomorphism, and let $b$ be the Labourie operator of its minimal Lagrangian extension. Then the eigenvalues of $b$ lie in $[\epsilon,1/\epsilon]$, where $\epsilon > 0$ depends only on $k$. Conversely, if the eigenvalues of $b$ lie in $[\epsilon,1/\epsilon]$, then $f$ is $k$-quasi-symmetric for some $k$ depending only on $\epsilon$.
\end{proposition}
\subsection{Fundamental forms and shape operator}
Let $M$ be a 3-dimensional hyperbolic manifold and let $S$ be an immersed surface. The induced metric on $S$ is the restriction of the metric of $M$ to the tangent bundle of $S$. We also call it the first fundamental form and denote it by $I$. Let $N$ be a unit normal vector field on $S$ and let $\nabla$ be the Levi-Civita connection of $M$. The shape operator $B:TS\to TS$ is defined by $Bu=-\nabla_uN$.\\
We define the second fundamental form $\II$ and the third fundamental form $\III$ by
$$
\II(u,v)=I(Bu,v),\qquad \III(u,v)=I(Bu,Bv),
$$
for any vector fields $u,v\in\Gamma(TS)$.\\
The extrinsic curvature of $S$, denoted by $K_{\mathrm{ext}}$, is the determinant of the shape operator $B$. It is related to the Gaussian curvature $K$ of $(S,I)$ by
$$
K_{\mathrm{ext}}=K+1.
$$
Where $B$ is invertible, the Gaussian curvature $K^*$ of $(S,\III)$ is related to $K$ by (see \cite[Proposition 3.12]{KrasnovSchlenker2007})
$$
K^*=\frac{K}{1+K}.
$$
\subsection{Measured laminations}\label{subsection-measured-lamination}For more details see \cite[Chapter I.4]{canary2006fundamentals}\cite{LM01}\cite[Chapter 8.6]{Thurston1986}
A lamination $\lambda$ of $\mathbb{H}^2$ is a collection of pairwise disjoint complete geodesics whose union is a closed subset of $\mathbb{H}^2$, where each geodesic in this collection is called a leaf of $\lambda$. For simplicity we also denote the union of leaves of $\lambda$ by $\lambda$. A measured lamination of $\mathbb{H}^2$ is a pair $(\lambda,\mu)$, where $\lambda$ is a geodesic lamination and $\mu$ is a transverse measure on $\lambda$. Where a transverse measure assigns to each arc $c$ transverse to $\lambda$ a locally finite Borel measure $\mu_c$ supported on $c\cap\lambda$. Moreover the measure should satisfies:
   \begin{itemize}
    \item If $c'$ is a subarc of $c$, then $\mu_{c'}=\mu_c|_{c'}$.
    \item Let $H:[0,1]\times[0,1]\to\mathbb{H}^2$ be a homotopy from
    $c$ to $c'$ through transverse embeddings $H_t=H(\cdot,t)$.
    Suppose that, for each $x\in[0,1]$, the path $t\mapsto H(x,t)$
    either stays on a single leaf of $\lambda$ or is disjoint from $\lambda$.
    Then the homeomorphism $\operatorname{tr}_{c',c}:=H_0\circ H_1^{-1}:c'\to c$
    satisfies $\mu_{c'}=\operatorname{tr}_{c',c}^{*}\mu_c$.
\end{itemize}
For simplicity, we also denote the measured lamination $(\lambda,\mu)$ just by $\lambda$, and we denote the space of measured laminations on $\mathbb{H}^2$ by $\mathcal{ML}(\mathbb{H}^2)$.\\
Let $\lambda\in\mathcal{ML}(\mathbb{H}^2)$ and let $c$ be an arc transverse to $\lambda$. We denote by $i(c,\lambda)$ the total transverse measure of $c$. Then, We define the Thurston norm of $\lambda$ to be $\|\lambda\|_{\mathrm{Th}}:=\sup\limits_{\ell_h(c)=1}i(c,\lambda)$, where the supremum is taken over all geodesic arcs of hyperbolic length one. We say that $\lambda$ is bounded if $\|\lambda\|_{\mathrm{Th}}<\infty$, and $C$-bounded if $\|\lambda\|_{\mathrm{Th}}\leq C$, and we denote the set of bounded measured laminations of $\mathbb{H}^2$ by $\mathcal{ML}_b(\mathbb{H}^2)$.\\
We equip $\mathcal{ML}(\mathbb{H}^2)$ with the weak$^*$ topology, in which a sequence $(\lambda_n)$ converges to $\lambda$ if $\int_c\varphi\,d\lambda_n$ converges to $\int_c\varphi\,d\lambda$ for every open geodesic arc $c$, and every continuous compactly supported function $\varphi$ on $c$.\\
A fact that we will use throughout this paper is that every uniformly bounded sequence $(\lambda_n)_{n\in\N}\subset\mathcal{ML}(\mathbb{H}^2)$ admits a subsequence converging in the weak$^*$ topology to a measured lamination $\lambda$ satisfying the same Thurston bound.
\section{Grafting}\label{section-grafting-descreption}
In this section, we explain in detail the construction of the grafting map $gr:\mathcal{ML}_b(\mathbb{H}^2)\to\mathcal{T}_1$. We first describe the construction of the grafted disk $Y_{\lambda}$ along a measured lamination $\lambda\in\mathcal{ML}(\mathbb{H}^2)$. We then show that, when $\lambda$ is bounded, the grafted disk $Y_{\lambda}$ is of hyperbolic conformal type, that is, it is conformally equivalent to the disk $\mathbb{D}$. Next, we prove that the retraction map (defined below) $\kappa_{\lambda}:Y_{\lambda}\to\mathbb{H}^2$ is a quasi-isometry when $Y_{\lambda}$ is endowed with its uniformizing hyperbolic metric. Consequently, $\kappa_{\lambda}$ extends to a quasisymmetric homeomorphism $f_{\lambda}:S^1\to S^1$, uniquely determined up to post-composition by an isometry after choosing a uniformization of $Y_{\lambda}$. We then define $gr(\lambda)=f_{\lambda}$ by choosing a normalization of $f_{\lambda}$.
\subsection{The grafted disc}\label{subsection-the-grafted-disc}
In this section we define the grafted disc $Y_{\lambda}$, where $\lambda \in \mathcal{ML}(\mathbb{H}^2)$ is a measured lamination. We follow the exposition of \cite{KT92, KP94,Bonsante2005}.\\
Roughly speaking, grafting the hyperbolic plane $\mathbb{H}^2$ along a measured lamination $\lambda\in\mathcal{ML}(\mathbb{H}^2)$ consists of cutting along its leaves and inserting flat strips instead. For example, when $\lambda$ consists of a single leaf $l$ with weight $\theta$, we cut $\mathbb{H}^2$ along $l$ and we insert an Euclidean strip of width $\theta$ between the two resulting hyperbolic half-planes (see Figure \ref{figure-grafting-grafting}). The grafted disc carries a natural complex projective structure and a $C^{1,1}$ metric, which agrees with the hyperbolic metric on the two half-planes and the Euclidean metric on the inserted strip. The same construction applies when $\lambda$ has finitely many leaves. For general measured laminations, the construction uses the theory of measured pleated surfaces developed by Epstein and Marden \cite{EpsteinMarden1987}. In this subsection, we explain how to associate a measured lamination to a complex projective structure of hyperbolic projective type on the disc (see below for definition), and how grafting along this lamination recovers the original projective structure.\\
Let $\tilde{S}$ be a simply connected surface endowed with a complex projective structure. For simplicity, we will use the same notation $\tilde{S}$ for the surface equipped with this projective structure, and let $D:\tilde{S}\to\mathbb{CP}^1$ denote its developing map. Pulling back the spherical metric of $\mathbb{CP}^1$ via $D$, we obtain a metric on $\tilde{S}$, that we denote its  completion by $\hat{S}$. Although the pullback metric depends on the choice of the developing map, its completion is well-defined independently of this choice (see \cite{KP94, KT92}). We assume that the projective structure on $\tilde{S}$ is of hyperbolic type, that is $\hat{S}\setminus\tilde{S}$ contains at least two points.\\
A subset $\Delta\subset\tilde{S}$ is called a round disk if the restriction of the developing map $D$ to $\Delta$ is a homeomorphism onto a round disk in $\mathbb{CP}^1$. This definition does not depend on the choice of the developing map, since M\"obius transformations preserve round disks in $\mathbb{CP}^1$. A disk $\Delta$ is called maximal if it is not contained in any larger disk, and let $\overline{\Delta}$ denote the closure of $\Delta$ in $\hat{S}$. It follows that the developing map $D$ extends continuously to $\overline{\Delta}$ and maps it onto the closed disk $\overline{D(\Delta)}$. Later, denote by $g_{\Delta}$ the pullback of the standard hyperbolic metric on $D(\Delta)$ by $D$. We therefore regard the boundary of $\Delta$ in $\hat{S}$ as the ideal boundary of $(\Delta,g_{\Delta})$.\\
Next, let $\Delta$ be a maximal disk, by maximality, and since $\tilde{S}$ is of hyperbolic projective type, the set $\Lambda_{\Delta}=\bar{\Delta}\setminus\tilde{S}$ contains at least two points. Denote by $CH(\Lambda_{\Delta})$ the convex hull of $\Lambda_{\Delta}$ in $(\Delta,g_{\Delta})$. Then, the following proposition follows.
\begin{proposition}[{\cite{KP94}}]
For every $p\in\tilde{S}$, there exists a unique maximal disk $\Delta$ such that $p\in CH(\Lambda_{\Delta})$.
\end{proposition}
It follows that
\[
\left\{CH(\Lambda_{\Delta})\mid \Delta \text{ is a maximal disk of } \tilde{S}\right\}
\]
forms a partition of $\tilde{S}$, called the canonical stratification of $\tilde{S}$ (see \cite{KP94}).\\
We define the dimension of a stratum as follows.
\begin{definition}
 We distinguish two types of strata.
\begin{enumerate}
\item If $\Lambda_{\Delta}$ consists of two points, then $CH(\Lambda_{\Delta})$ is the complete geodesic in $(\Delta,g_{\Delta})$ joining these two points. We call it a one-dimensional stratum.
\item If $\Lambda_{\Delta}$ consists of at least three points, then $CH(\Lambda_{\Delta})$ is a convex subset of $(\Delta,g_{\Delta})$ with nonempty interior. We call it a two-dimensional stratum.
\end{enumerate}
\end{definition}
Using this canonical stratification, we define a metric $\tau$ on $\tilde{S}$ by setting $\tau_p=(g_{\Delta})_p$, where $\Delta$ is the unique maximal disk such that $p\in CH(\Lambda_{\Delta})$. This defines a conformal $C^{1,1}$ metric on $\tilde{S}$, called the Thurston metric (see \cite{KP94}). Next we will use this stratification to construct a pleated surface, and from the pleated surface we get a measured lamination on $\mathbb{H}^2$.\\
We define a map $\Phi:\tilde S\to\mathbb{H}^3$ as follows. Let $p\in\tilde S$, and let $CH(\Lambda_{\Delta})$ be the unique stratum containing $p$. Therefore, the disk $D(\Delta)$ determines a totally geodesic plane $P_{\Delta}\subset\mathbb{H}^3$, whose boundary at infinity is $\partial D(\Delta)$. Then, we define $\Phi(p)$ to be the image of $D(p)$ under the canonical projection from $D(\Delta)$ onto $P_{\Delta}$. Note that for any maximal disc $\Delta$, $\Phi(CH(\Lambda_{\Delta}))$ lies either a totally geodesic plane or on a geodesic. The map $\Phi: \tilde S \to \mathbb{H}^3$ is called a pleated surface.\\
Note that the map $\Phi:\tilde S\to\mathbb{H}^3$ is not necessarily locally injective, and denote $\mathcal{B}$ to be the union of the one-dimensional strata on which $\Phi$ fails to be injective. Following \cite[Section 2.3]{KT92}, we construct a quotient space $\tilde S'$ by collapsing these regions, identifying the boundary points of the complementary components that have the same image under $\Phi$. The resulting surface $\tilde S'$ with its induced metric is isometric to a convex subset of $\mathbb{H}^2$ (see \cite[Theorem 2.5.3]{BenedettiBonsante2009}). In this paper we restrict our attention to the case when $\tilde S'$ is complete without boundary. In that case, by being simply connected, $\tilde S'$ is isometric to $\mathbb{H}^2$.\\
The map $\Phi$ is injective on each two-dimensional stratum, so failure of local injectivity can only occur along the one-dimensional strata. On the other hand, the images of the one-dimensional strata under the projection map form a geodesic lamination on $\tilde S'$, where the dihedral angles between the totally geodesic planes associated with the maximal disks determine a transverse measure on this lamination (see \cite[Section 2.4]{KT92}). Thus, this construction associates a measured geodesic lamination $\lambda\in\mathcal{ML}(\mathbb{H}^2)$ to the given complex projective structure.\\
The retraction map plays a central role in our work, and we introduce it formally in the following definition (see Figure \ref{figure-grafting-grafting}).
\begin{definition}\label{def-the-retraction-map}
Let $\tilde S$ be a simply connected complex projective surface. The retraction map
\[
\kappa:\tilde S\longrightarrow\mathbb{H}^2
\]
is the natural projection onto the quotient space $\tilde S'$, identified with $\mathbb{H}^2$.
\end{definition}
The map $\kappa$ is $1$-Lipschitz, and restricts to an isometry on each stratum of the canonical stratification. More precisely, it maps each two dimensional stratum isometrically onto the closure
of a connected component of $\mathbb H^2 \setminus \lambda$ and each one dimensional stratum isometrically onto a leaf of $\lambda$.\\
Moreover, if $l$ is a leaf of $\lambda$ of weight $\theta$, then $\kappa^{-1}(\ell)$ is a Euclidean strip isometric to $l \times [0,\theta]$, on which $\kappa$ is given by $\kappa(x,t)=x.$\\
The construction described above associates a measured geodesic lamination $\lambda\in\mathcal{ML}(\mathbb{H}^2)$ to a simply connected complex projective surface of hyperbolic projective type. This correspondence gives the following parametrization.
\begin{theorem}[{\cite{KP94,KT92,EpsteinMarden1987}}]\label{thm-grafting-homeo}
With the identifications and normalizations fixed above, the correspondence described above is a homeomorphism between the space of complex projective structures of hyperbolic projective type on $\D$ whose associated surface $\tilde S'$ is isometric to $\mathbb{H}^2$ (up to projective equivalence preserving this identification) and $\mathcal{ML}(\mathbb{H}^2)$, equipped with the weak$^*$ topology.
\end{theorem}
The inverse of this correspondence is called grafting, precisely,
\begin{definition}\label{def-3.4}
For $\lambda\in\mathcal{ML}(\mathbb{H}^2)$, the grafting of $\mathbb{H}^2$ along $\lambda$, denoted by $Gr_\lambda(\mathbb{H}^2)$, is the complex projective structure on $\D$ associated to $\lambda$ by the inverse of the above correspondence.
\end{definition}
Moreover, this correspondence is equivariant. More precisely, if $\tilde S$ is the universal cover of a hyperbolic projective surface $S$, with developing map equivariant under a representation $\rho_{\mathbb{C}}:\pi_1(S)\longrightarrow\PSL(2,\mathbb{C})$, then $\lambda$ is invariant under a naturally associated representation $\rho_{\mathbb{R}}:\pi_1(S)\longrightarrow\PSL(2,\mathbb{R})$. Furthermore, the image $\Gamma=\rho_{\mathbb{R}}(\pi_1(S))$ is discrete, and $\mathbb{H}^2/\Gamma$ is homeomorphic to $S$.\\
In the next subsection, we will focus on bounded laminations, but before that it is worth describing in what sense projective structures on the
disc converge, as this will be needed for proofs later in the paper. The relevant topology is local uniform convergence of normalized developing maps, for more details, see \cite[Section 2.1]{KT92}.\\
Let $(Y_n)$ be a sequence of grafted discs as described above, and let
$Y$ also be a grafted disc as described above. Since all $Y_n$ and $Y$
are diffeomorphic to the disc, there exists an orientation-preserving
diffeomorphism $\phi_n:Y\to Y_n$ for every $n$.
We say that $(Y_n)$ converges to $Y$ if there exist
orientation-preserving diffeomorphisms $\phi_n:Y\to Y_n$ and
Möbius transformations $A_n$ such that
\[
A_n\circ\operatorname{dev}_n\circ\phi_n
\longrightarrow \operatorname{dev}
\]
uniformly on compact subsets of $Y$. We also require that, whenever
$\operatorname{dev}|_K$ is an embedding on a compact subset $K\subset Y$,
the restriction $(\operatorname{dev}_n\circ\phi_n)|_K$ is an embedding
for all sufficiently large $n$.
\subsection{Grafting along bounded measured lamination}\label{subsection-grafting-along-bounded}
Our aim in this subsection is to study grafting along bounded measured laminations. We first draw the reader's attention to the fact that a projective structure of hyperbolic type is not necessarily conformally hyperbolic (that is, its universal cover is not necessarily conformally equivalent to $\mathbb{D}$). A simple example is the cylinder $\mathbb{CP}^1\setminus\{0,\infty\}$, which is projectively hyperbolic but conformally it can be equivalent to a quotient of $\mathbb{C}$, and hence has $\mathbb{C}$ as its universal cover. We begin by showing that when a measured lamination $\lambda\in\mathcal{ML}(\mathbb{H}^2)$ is bounded, the surface obtained by grafting $\mathbb{H}^2$ along $\lambda$ is of hyperbolic conformal type. In order to do so, we recall the following length formula for grafting, following McMullen \cite[Proof of Theorem 3.1]{McMullen1998}.
\begin{lemma}[{\cite[proof of Theorem 3.1]{McMullen1998}}]\label{mcmullen}
Let $\lambda\in\mathcal{ML}(\mathbb{H}^2)$, and let
$\kappa:Y_{\lambda}\to\mathbb{H}^2$ be the retraction map.
Let $\alpha : [0,1] \to \mathbb{H}^2$ be a compact geodesic arc transverse to $\lambda$.
For any $x\in\kappa^{-1}(p)$ and $y\in\kappa^{-1}(q)$, there exists a
rectifiable arc $\tilde\alpha$ joining $x$ to $y$ and projects onto
$\alpha$ under $\kappa$ such that
$$
\ell_{\tau}(\tilde\alpha)
\leq \ell_{\mathbb{H}^2}(\alpha)+i(\alpha,\lambda),
$$
where $i(\alpha,\lambda)$ includes any atoms at the endpoints of $\alpha$.
If $\alpha$ lies along a leaf of $\lambda$, the same estimate holds with
the weight of that leaf in place of $i(\alpha,\lambda)$.
\end{lemma}
A direct consequence of Lemma \ref{mcmullen} is that whenever the measured lamination $\lambda \in \mathcal{ML}(\mathbb{H}^2)$ is bounded, the retraction map $\kappa: Y_{\lambda} \to \mathbb{H}^2$ is quasi-isometric when $Y_{\lambda}$ is endowed with its Thurston metric.
\begin{proposition}\label{prop-tau-quasi-isometric}
Let $\lambda \in \mathcal{ML}(\mathbb{H}^2)$ be a bounded measured lamination, and let $\tau_{\lambda}$ be the Thurston metric on $Y_{\lambda}$, the grafted disc along $\lambda$. Then the retraction map $\kappa: (Y_{\lambda},\tau_{\lambda}) \to \mathbb{H}^2$ is a quasi-isometry with constants depending only on $\|\lambda\|_{Th}$.
\end{proposition}
\begin{proof}
The first inequality $d_{\mathbb{H}^2}(\kappa(x),\kappa(y)) \leq d_{\tau}(x,y)$ comes from the fact that $\kappa$ is an isometry on each hyperbolic piece of $Y_{\lambda}$ and projects the flat part onto the corresponding leaves of $\lambda$ without increasing lengths.\\
For the reverse inequality, consider $x,y \in Y_{\lambda}$ and let $\alpha$ be the geodesic arc in $\mathbb{H}^2$ joining $\kappa(x)$ to $\kappa(y)$. By the length estimate in Lemma \ref{mcmullen} (see also \cite[Remark~3.6.5]{BenedettiBonsante2009}), we may choose an arc $\tilde\alpha$ joining $x$ to $y$ and projecting to $\alpha$ under $\kappa$ such that $\ell_{\tau}(\tilde\alpha) \leq i(\alpha,\lambda) + \ell_{\mathbb{H}^2}(\alpha)$. Recall that $i(\gamma,\lambda) \leq M$ for every transverse geodesic arc $\gamma$ of length $1$, where $M = \|\lambda\|_{Th}$. Subdividing $\alpha$ into at most $1+\ell_{\mathbb{H}^2}(\alpha)$ subarcs of length less than $1$ gives $i(\alpha,\lambda) \leq M(1+\ell_{\mathbb{H}^2}(\alpha))$, and recall that $d_{\mathbb{H}^2}(\kappa(x),\kappa(y)) = \ell_{\mathbb{H}^2}(\alpha)$. Therefore,
$$
d_{\tau}(x,y) \leq \ell_{\tau}(\tilde\alpha)
\leq M + (1+M)d_{\mathbb{H}^2}(\kappa(x),\kappa(y)).
$$
\end{proof}
Before proceeding further we state the following lemma in which we rely our statement in this subsection on it. The following lemma is a direct consequence of the main Theorem of \cite{BonkEremenko2000}.
\begin{lemma}\cite{BonkEremenko2000}\label{lemma-bonk-eremenko}
Let $(S,\tau)$ be an open simply connected surface with a nonpositively curved metric in the sense of Aleksandrov. If $(S,\tau)$ is $\delta$-Gromov hyperbolic, then $S$ is conformally equivalent to $\D$. Moreover, denoting by $h$ its complete conformal hyperbolic metric, the identity $id:(S,h)\to(S,\tau)$ is $C$-Lipschitz, where $C$ depends only on $\delta$.
\end{lemma}
\begin{proof}
We argue by contradiction and assume that $(S,\tau)$ is conformally equivalent to $\C$. Since $\tau$ is nonpositively curved in the sense of Aleksandrov and $(S,\tau)$ is $\delta$-Gromov hyperbolic, implication $(i)\implies(iv)$ of the main theorem of \cite{BonkEremenko2000} gives a constant $C>0$, such that every holomorphic map $f:\D\to(S,\tau)$ satisfies $\|f'(z)\|<C$ for all $z\in\D$. Here $\|f'(z)\|$ is evaluated with respect to $\tau$ and the Poincar\'e hyperbolic metric on $\D$.\\
Let $\Phi:\C\to(S,\tau)$ be a conformal uniformization, chosen so that $\tau$ has positive density at $\Phi(0)$. For each $R>0$, define $f_R:\D\to S$ by $f_R(z)=\Phi(Rz)$. Since all these maps send $0$ to $\Phi(0)$, we have that $\|f_R'(0)\|=R\|f_1'(0)\|$. As $\|f_1'(0)\|>0$, taking $R$ sufficiently large contradicts the uniform bound. Thus, by the uniformization theorem, $(S,\tau)$ is conformally equivalent to $\D$.\\
To show that $(S,\tau)$ is $C$ lipchitz to its conformal hyperbolic metric, consider  $u: \D \to (S,\tau)$ to be the uniformization.  The uniformization is in particular a holomorphic map that satisfies $\|u'(z)\| < C$ $\forall z \in \D$. Therefre, by denoting the hyperbolic metric on the disc by $h$,
$$
(u^*\tau)_z=\|u'(z)\|^2(h_{\D})_z\leq C^2(h_{\D})_z.
$$
\end{proof}

The crucial point for us is that Lemma \ref{lemma-bonk-eremenko} and Proposition \ref{prop-tau-quasi-isometric} imply that, whenever $\lambda\in\mathcal{ML}(\mathbb{H}^2)$ is bounded, the grafted surface $Y_\lambda$ is conformally equivalent to the unit disc $\D$.
\begin{proposition}\label{prop-grafted-conformal-disc}
If $\lambda\in\mathcal{ML}(\mathbb{H}^2)$ is bounded, then $(Y_\lambda,\tau)$ is conformally equivalent to $\D$.
\end{proposition}
\begin{proof}
It follows from Proposition \ref{prop-tau-quasi-isometric} that $(Y_\lambda,\tau)$ is quasi-isometric to $\mathbb{H}^2$ and is therefore Gromov hyperbolic. Since $Y_\lambda$ is simply connected and $\tau$ is nonpositively curved in the sense of Aleksandrov, Lemma \ref{lemma-bonk-eremenko} implies that $Y_\lambda$ is conformally equivalent to $\D$.
\end{proof}
Thus, whenever $\lambda\in\mathcal{ML}(\mathbb{H}^2)$ is bounded, we denote by $h_\lambda$ the unique complete hyperbolic metric on $Y_\lambda$ in the conformal class of $\tau$. Then, the following lemma holds.
\begin{lemma}\label{kappa-poincare-quasi-isometry}
Let $\lambda$ be a bounded measured lamination with $M = \|\lambda\|_{Th}$. Then $\kappa: (Y_{\lambda},h_{\lambda}) \to \mathbb{H}^2$ is quasi-isometric and the quasi-isometric constants depend on $M$ only.
\end{lemma}
\begin{proof}
Since the lamination $\lambda$ is bounded, Propositon \ref{prop-grafted-conformal-disc} implies that
$(Y_{\lambda},\tau_{\lambda})$ is quasi-isometric to $\mathbb{H}^2$ with constants depending only on $M$. Consequently, $(Y_{\lambda},\tau_{\lambda})$ is $\delta(M)$-Gromov-hyperbolic.\\
Each $(Y_{\lambda},\tau_{\lambda})$ is a simply connected, non-positively curved Alexandrov surface (recall that the Thurston metric is $C^{1,1}$ and has non-positive curvature). Therefore, Lemma \ref{lemma-bonk-eremenko} implies that
$id:(Y_\lambda,h_\lambda)\to(Y_\lambda,\tau_\lambda)$
is $C(M)$-Lipschitz. Conversely, by construction of the Thurston metric, the Poincaré metric is bounded above by the Thurston metric (see, for example, \cite[Section 5]{KP94}), so the inverse identity $\mathrm{id} : (Y_\lambda, \tau_\lambda) \to (Y_\lambda, h_\lambda)$ is $1$-Lipschitz. Thus these metrics are bilipschitz equivalent,
with constants depending only on $M$. Composing this identity
with the quasi-isometry
$\kappa:(Y_\lambda,\tau_\lambda)\to\mathbb{H}^2$
proves the lemma.
\end{proof}
Consequently, whenever $\lambda$ is bounded, choosing a
uniformization $\Phi_\lambda:\mathbb{H}^2\longrightarrow (Y_\lambda,h_\lambda)$ gives a quasi-isometry $\kappa_\lambda\circ\Phi_\lambda:
    \mathbb{H}^2\longrightarrow\mathbb{H}^2$.
Its boundary extension is therefore a quasisymmetric
homeomorphism of $S^1$. This leads to the following definition.

\begin{definition}
For each $\lambda\in\mathcal{ML}_b(\mathbb{H}^2)$, choose a
uniformization $\Phi_\lambda:\mathbb{H}^2\longrightarrow (Y_\lambda,h_\lambda)$
such that the boundary extension
$f_\lambda:S^1\longrightarrow S^1$ of
$\kappa_\lambda\circ\Phi_\lambda$ is normalized by $f(i) = i, \forall i \in \{0,1,\infty\}$. We define the grafting map by
\begin{align*}
  gr:
    \mathcal{ML}_b(\mathbb{H}^2)
    &\longrightarrow \mathcal{T}_1,\\
    \lambda &\longmapsto f_\lambda.
\end{align*}
\end{definition}
\subsection{Grafting is continuous}\label{subsection-grafting-continous}
In this subsection we will show that the map $gr: \mathcal{ML}(\mathbb{H}^2) \to \mathcal{T}_1$ is continuous in the sense of the following proposition.
\begin{proposition}\label{prop-graf-is-continous}
Let $\lambda_n$ be a sequence of $M$-bounded measured laminations converging in the weak-* topology to an $M$-bounded measured lamination $\lambda$.
It follows that $f_{\lambda_n}$ converge in the $C^0$ topology of $S^1$ to $f_{\lambda}$.
\end{proposition}
Recall that the correspondence sending a measured lamination $\lambda\in\mathcal{ML}(\mathbb{H}^2)$ to the grafted disc $Y_{\lambda}$ is continuous for the topology described in \cite[Section 2.1]{KT92}, based on compact-open convergence of developing maps. More precisely, Benedetti and Bonsante \cite[Proposition 3.5.4 and the proof of Theorem 4.3.6]{BenedettiBonsante2009} show that there exist identifications $\Phi_n:Y_\lambda\to Y_{\lambda_n}$ such that $\Phi_n^*\tau_n$ converge to $\tau$, $dev_n\circ\Phi_n$ converge to $dev$, and $\kappa_n\circ\Phi_n$ converge to $\kappa$, all  uniformly on compact subsets.\\
However, we have not yet established that the normalized uniformization of $Y_{\lambda}$ varies continuously with $\lambda$. This will be the subject of the next proposition, whose proof follows an argument similar to that of \cite[Section 2.6]{AlvarezSmith2021}.

\begin{lemma}\label{lemma-uniformizations-converge}
Let $(\lambda_n)$ be a sequence of uniformly $M$-bounded measured
laminations on $\mathbb{H}^2$ converging to an $M$-bounded measured lamination $\lambda$ in the weak$^*$
topology. Let $u_n:\D\to Y_{\lambda_n}$ and $u:\D\to Y_\lambda$
be the uniformizations normalized so that the boundary extensions
of $\kappa_n\circ u_n$ and $\kappa\circ u$ fix $\{0,1,\infty\}$.
Choose identifications $\Phi_n:Y_\lambda\to Y_{\lambda_n}$
as described above. Then $\Phi_n^{-1}\circ u_n$ converge to $u$ uniformly on
compact subsets of $\D$.
\end{lemma}
\begin{proof}
First, recall that by Lemma \ref{lemma-bonk-eremenko}, there exists $L>1$, depending only on $M$, such that
$$h\leq u_n^*\tau_n\leq Lh,$$
where $\tau_n$ is the Thurston metric on $Y_{\lambda_n}$ and $h$ is the conformal hyperbolic metric on $\D$.\\
Also recall that $\kappa_n\circ u_n:\D\to\D$ are uniformly quasi-isometric embeddings with constants depending only on $M$ (see Lemma \ref{kappa-poincare-quasi-isometry}). Combining this with the fact that these maps are normalized and uniformly Lipschitz, Lemma \ref{lemma-normalized-quasi-isometries} implies that, after passing to a subsequence, $\kappa_n\circ u_n$ converge pointwise to a quasi-isometric embedding (however, this limit is not known). In particular, the points $\kappa_n\circ u_n(o)$ belongs to a compact subset of $\D$, where $o$ is a fixed point of $\D$. By our choice of the identifications $\Phi_n$, as explained in the paragraph just above the statement of the lemma, the maps $\kappa_n\circ\Phi_n:Y_\lambda\to\D$ converge to $\kappa:Y_\lambda\to\D$. Let $p\in Y_\lambda$ be such that $\kappa_n\circ\Phi_n(p)$ converges to the same limit as $\kappa_n\circ u_n(o)$. In particular, $d_{\mathbb{H}^2}(\kappa_n\circ u_n(o),\kappa_n\circ\Phi_n(p))$ is uniformly bounded. Since the maps $\kappa_n$ are uniformly quasi-isometric embeddings, the distances $d_{\tau_n}(u_n(o),\Phi_n(p))$ are uniformly bounded.\\
Our aim is to apply Arzel\`a--Ascoli to obtain, after passing to a subsequence, convergence of $\Phi_n^{-1}\circ u_n:\D\to Y_\lambda$ uniformly on compact subsets to a continuous map $v$, and then to show that $v$ is a homeomorphism. First, let us show that for every compact set $K\subset\D$, there exists a compact set $K'\subset Y_\lambda$ such that $\Phi_n^{-1}\circ u_n(K)\subset K'$ for any $n$.
Choose $R>0$ such that $K\subset B_{\mathbb{H}^2}(o,R)$, and let $z\in B_{\mathbb{H}^2}(o,R)$. Recall that $h\leq u_n^*\tau_n\leq Lh$. Then
\begin{align*}
d_{\tau_n}\bigl(u_n(z),\Phi_n(p)\bigr)
&\leq d_{\tau_n}\bigl(u_n(z),u_n(o)\bigr)
+d_{\tau_n}\bigl(u_n(o),\Phi_n(p)\bigr)\\
&\leq\sqrt L\,R+C=:C(R).
\end{align*}
Equivalently, $d_{\Phi_n^*\tau_n}\bigl(\Phi_n^{-1}(u_n(z)),p\bigr)\leq C(R)$.\\
Consider $K'=\overline B_\tau(p,4C(R))$, which is compact because $\tau$ is complete. Since $\Phi_n^*\tau_n$ converge uniformly on compact subsets to $\tau$, for sufficiently large $n$ we have $\Phi_n^*\tau_n\geq\frac14\tau$ on $K'$. Since $\Phi_n^*\tau_n\geq\frac14\tau$ on $K'$, note that
$$
d_{\Phi_n^*\tau_n}(p,Y_\lambda\setminus K')
\geq\frac12 d_\tau(p,Y_\lambda\setminus K')=2C(R).
$$
Together with $d_{\Phi_n^*\tau_n}\bigl(p,\Phi_n^{-1}(u_n(z))\bigr)\leq C(R)$, this implies that $\Phi_n^{-1}(u_n(z))\in K'$, and hence $\Phi_n^{-1}\circ u_n(K)\subset K'$. Moreover, the estimate
\begin{align*}
d_\tau\bigl(\Phi_n^{-1}(u_n(z)),\Phi_n^{-1}(u_n(w))\bigr)
&\leq 2\,d_{\tau_n}\bigl(u_n(z),u_n(w)\bigr)\\
&\leq 2\sqrt L\,d_h(z,w)
\end{align*}
shows that the maps $\Phi_n^{-1}\circ u_n$ are equicontinuous on compact subsets of $\D$. In conclusion the maps $\Phi_n^{-1} \circ u_n$ converge (up to extracting) uniformly on compact subsets to a map $v: \D \to Y_{\lambda}$.\\
Our aim now is to show that $v$ is bijective. Recall that, on each fixed hyperbolic ball and for sufficiently large $n$,
$$
\frac12 d_h(z,w)
\leq d_\tau\bigl(\Phi_n^{-1}(u_n(z)),\Phi_n^{-1}(u_n(w))\bigr)
\leq 2\sqrt L\,d_h(z,w).
$$
Passing to the limit gives
$$
\frac12 d_h(z,w)
\leq d_\tau\bigl(v(z),v(w)\bigr)
\leq 2\sqrt L\,d_h(z,w)
$$
for all $z,w\in\D$. These inequalities imply that $v$ is continuous and injective, and that its image is closed by completeness of $(\D,h)$. Its image is also open by invariance of domain. Since $Y_\lambda$ is connected, $v$ is surjective and hence a homeomorphism.\\
Our last step is to show that $v$ is a biholomorphism, and hence a uniformization of $Y_\lambda$. Recall that the holomorphic maps $\operatorname{dev}_n\circ u_n=(\operatorname{dev}_n\circ\Phi_n)\circ(\Phi_n^{-1}\circ u_n)$ converge uniformly on compact subsets to $\operatorname{dev}\circ v$, which is therefore holomorphic. Since $\operatorname{dev}$ is locally biholomorphic, $v$ is also holomorphic. As $v$ is homeomorphism, it is biholomorphic.
\end{proof}
We therefore obtain the following lemma.
\begin{lemma}\label{kappamu-converge}
Under the assumptions of Lemma \ref{lemma-uniformizations-converge}, the maps $\kappa_n\circ u_n$ converge to $\kappa\circ u$ uniformly on compact subsets of $\D$.
\end{lemma}
\begin{proof}
Choose the identifications $\Phi_n$ as above. By Lemma \ref{lemma-uniformizations-converge}, $\Phi_n^{-1}\circ u_n$ converge to $u$ locally uniformly, while $\kappa_n\circ\Phi_n$ converge to $\kappa$ locally uniformly by construction. Since the images of each compact subset of $\D$ under $\Phi_n^{-1}\circ u_n$ lie in a common compact subset of $Y_\lambda$, we obtain $
\kappa_n\circ u_n=(\kappa_n\circ\Phi_n)\circ(\Phi_n^{-1}\circ u_n)$ converge to $\kappa\circ u$
uniformly on compact subsets of $\D$.
\end{proof}
Adding the next lemma, we deduce a proof of Proposition \ref{prop-graf-is-continous}.
\begin{lemma}[{\cite[Lemma 4.8]{BDMS21}}]\label{lemma-quasi-sisometry-converge-implies-boundary-converge}
Let $F_n:\mathbb{H}^2\to\mathbb{H}^2$ be a sequence of
quasi-isometric embeddings with uniform quasi-isometry constants,
converging pointwise to a quasi-isometric embedding
$F:\mathbb{H}^2\to\mathbb{H}^2$.
Denote by $f_n,f:S^1\to S^1$ the boundary extensions of $F_n$ and $F$,
respectively. Then $f_n$ converges uniformly to $f$ on $S^1$.
\end{lemma}
Now we can prove Proposition \ref{prop-graf-is-continous}.
\begin{proof}
Under the hypothesis of Proposition \ref{prop-graf-is-continous}, Lemma \ref{kappamu-converge} implies that $\kappa_{\lambda_n} \circ u_n$ converge to $\kappa \circ u$. And Lemma \ref{lemma-quasi-sisometry-converge-implies-boundary-converge} implies that the boundaries of $\kappa_{\lambda_n} \circ u_n$, therefore $f_{\lambda_n}$ converge to the boundary of $\kappa \circ u$, therefore $f_{\lambda}$, on the $C^0$ topology of $S^1$.
\end{proof}
\section{Grafting and cosmological time in Minkowski space}\label{section-cosmological-flow}
The three-dimensional Minkowski space, denoted by $\R^{2,1}$, consists of $\R^3$ endowed with a nondegenerate symmetric bilinear form of signature $(2,1)$. It is the standard model for flat Lorentzian geometry in dimension three, that is every flat Lorentzian three-manifold is locally isometric to it. A remarkable class of flat Lorentzian three-manifolds consists of maximal globally hyperbolic manifolds with compact Cauchy surfaces of genus $g\geq 2$. Mess \cite{Mess2007} showed that, up to time reversal, these manifolds are quotients of future domains of dependence, which were subsequently studied in their own right \cite{BonsanteSeppi2017,BonsanteSeppiSmillie2023}.
The work of Benedetti and Bonsante \cite{BenedettiBonsante2009} establishes a close connection between grafting and Minkowski domains of dependence by showing that the induced metric on a cosmological time level (defined below) is, up to rescaling, isometric to the Thurston metric on the grafted surface. Belraouti \cite{Belraouti2017} later related these levels to constant mean curvature surfaces, and we will use this framework to show the properness of the grafting map (in the sense of Proposition~\ref{prop-grafting-is-proper}).
\subsection{The three-dimensional Minkowski space \texorpdfstring{$\R^{2,1}$}{R(2,1)}}\label{sub-geometry-of-minkowski}
In this subsection, we describe the geometry of $\mathbb{R}^{2,1}$, for proofs or more  details see \cite{BenedettiBonsante2009,BonsanteSeppi2017}. We denote by $\mathbb{R}^{2,1}$ the three-dimensional Minkowski space, that is, $\mathbb{R}^3$ endowed with the bilinear form:
$$\langle x,y\rangle_{2,1} = x^1y^1 + x^2y^2 - x^3y^3.$$
It is well known that the group $\mathrm{Isom}^+(\mathbb{R}^{2,1})$ of isometries of $\mathbb{R}^{2,1}$ preserving orientation and time orientation is isomorphic to the semidirect product
$$\mathrm{Isom}^+(\mathbb{R}^{2,1}) \cong \mathrm{SO}_0(2,1) \ltimes \mathbb{R}^3.$$
Where $\mathrm{SO}(2,1)$ is the group of linear isometries of $\langle\cdot,\cdot\rangle_{2,1}$, and $\mathrm{SO}_0(2,1)$ is its connected component of the identity, which is isomorphic to $\mathrm{PSL}_2(\mathbb{R})$, the isometry group of $\mathbb{H}^2$. Moreover $\mathbb{R}^3$ acts on $\mathbb{R}^{2,1}$ by translations.\\
A vector $v \in T_x\mathbb{R}^{2,1} \simeq \mathbb{R}^{2,1}$ is said to be spacelike (resp. timelike, lightlike) if $\langle v,v\rangle_{2,1} > 0$ (resp. $\langle v,v\rangle_{2,1} < 0$, $\langle v,v\rangle_{2,1} = 0$ and $v \neq 0$). Similarly, a plane through a point is called spacelike (resp. timelike, lightlike) if its orthogonal line is timelike (resp. spacelike, lightlike). Equivalently, a plane is spacelike if the restriction of $\langle\cdot,\cdot\rangle_{2,1}$ to it is positive definite. A curve or a surface is called spacelike (resp. timelike, lightlike) if all of its tangent vectors or tangent planes are.\\
For instance, the hyperbolic plane $\mathbb{H}^2$ can be embedded as a spacelike surface in $\mathbb{R}^{2,1}$. Indeed,
$$\mathbb{H}^2 = \{x \in \mathbb{R}^{2,1} \mid \langle x,x\rangle_{2,1} = -1,\ x^3 > 0\}.$$
Therefore, every future-pointing timelike vector of unit length is identified with a point of $\mathbb{H}^2$. In particular, considering the future-pointing unit normal of a spacelike surface defines a map from that surface to $\mathbb{H}^2$, called the Gauss map, which will be used widely in this section.\\
Finally, we define the future cone of a point $x_0 \in \mathbb{R}^{2,1}$ to be
$$I^+(x_0) = \{x \in \mathbb{R}^{2,1} \mid \langle x - x_0,\, x - x_0\rangle_{2,1} < 0,\ (x - x_0)^3 > 0\},$$
that is, it is the set of points that can be connected to $x_0$ by a future-pointing timelike segment.
\subsection{Domain of dependence}\label{subsection-domain-of-dependence}
A domain of dependence $D\subset\R^{2,1}$ is an open convex domain that coincides with the intersection of the futures of its lightlike support planes. We require that there are at least two nonparallel such planes, in particular, $D$ is future complete (see \cite{BenedettiBonsante2009}).
Such domains arise naturally in the study of flat globally
hyperbolic manifolds. Consider $S$ to be a closed oriented surface of genus at least two, and let
$\rho:\pi_1(S)\to\operatorname{Isom}_0(\R^{2,1})$
be a representation whose linear part is discrete and faithful, where $\operatorname{Isom}_0(\R^{2,1})$ denotes the group of isometries preserving orientation and time orientation. Mess showed that $\rho(\pi_1(S))$ does not act properly
discontinuously on all of $\R^{2,1}$, but preserves a unique
future-complete domain of dependence $D_\rho$ on which it acts freely and properly discontinuously. The quotient
$D_\rho/\rho(\pi_1(S))$ is a maximal globally hyperbolic flat manifold homeomorphic to $S \times \R$.
Conversely, every oriented and time-oriented maximal globally hyperbolic flat manifold  homeomorphic to $S \times \R$ arises in this way (see \cite{Mess2007,BenedettiBonsante2009}).\\
When a domain of dependence in $\mathbb{R}^{2,1}$ is invariant under an affine deformation of a cocompact Fuchsian group, it admits a unique foliation by spacelike surfaces of constant mean curvature, as proved by Andersson, Barbot, Béguin and Zeghib \cite{BBZ03,BBZ07,ABBZ12}, and a unique foliation by spacelike surfaces of constant negative Gaussian curvature, as proved by Barbot, Béguin and Zeghib \cite{BarbotBeguinZeghib2011}. These results were later extended beyond the invariant setting by Bonsante, Seppi and Smillie. In particular, Bonsante and Seppi proved that every domain of dependence, other than a wedge (the common future of two nonparallel lightlike planes), admits a unique foliation by spacelike surfaces of constant negative Gaussian curvature \cite{BonsanteSeppi2017}. Together with Smillie, they proved that every domain of dependence admits a unique foliation by spacelike surfaces of constant mean curvature \cite{BonsanteSeppiSmillie2023}. In the next subsections we will define the time-levels and see their relation to the previous foliations.
\subsection{Initial singularity and dual measured lamination}\label{subsection-initial-singularity}
Our aim in this subsection is to define the cosmological time function and its relation to grafting. To do so, we first define the initial singularity. Let $D\subset\R^{2,1}$ be a domain of dependence. Its initial singularity is defined by
\[
\Sigma(D):=\{p\in\partial D:\text{$D$ admits a spacelike support plane at $p$}\}.
\]
By \cite[Proposition 3.3.3 and Equation (3.2)]{BenedettiBonsante2009}, there is a canonical retraction $r:D\to\Sigma(D)$ such that every $p\in D$ admits the decomposition
\[
p=r(p)+T(p)N(p).
\]
Here $N(p)$ is the future-directed unit timelike normal to a spacelike support plane of $D$ at $r(p)$, and $T(p)$ is the Lorentzian length of the segment $[r(p),p]$, namely
\[
T(p)=\sqrt{-\langle p-r(p),p-r(p)\rangle_{2,1}}.
\]
This decomposition defines a $C^{1,1}$ submersion $T:D\to(0,+\infty)$, called the cosmological time, and a map $N:D\to\mathbb H^2$, called the cosmological Gauss map.\\
From \cite[Proposition 3.7.2]{BenedettiBonsante2009}, the initial singularity $\Sigma(D)$, endowed with its intrinsic path metric, is an $\mathbb R$-tree. If the cosmological Gauss map is surjective, this tree is dual to a measured geodesic lamination $\lambda\in\mathcal{ML}(\mathbb H^2)$. Conversely, every measured geodesic lamination $\lambda\in\mathcal{ML}(\mathbb H^2)$ determines a domain of dependence $D_\lambda$, unique up to translation, whose cosmological Gauss map is surjective and whose initial singularity is dual to $\lambda$ \cite[Corollary 1.4.3]{BenedettiBonsante2009}.
\subsection{Cosmological levels}\label{subsection-cosmological-levels}
Let $D$ be a domain of dependence whose cosmological Gauss map $N$ is surjective. Recall that the cosmological time $T:D\to(0,+\infty)$ is a $C^{1,1}$ submersion (see Section \ref{subsection-initial-singularity}). Consequently, for every $t>0$, the level surface
$$
S_t:=T^{-1}(t)
$$
is a spacelike $C^{1,1}$ surface.
Let $\lambda$ be the dual measured lamination of $D$, and denote by $I_t$ the induced metric on $S_t$. The construction of Benedetti and Bonsante \cite[Section 3.5.2 and Theorem 4.3.6]{BenedettiBonsante2009}, gives an isometry
$$
\Phi_t:(S_t,t^{-2}I_t)\longrightarrow
(Y_{\lambda/t},\tau_{\lambda/t}),
$$
where $Y_{\lambda/t}$ is the disc obtained by grafting $\mathbb H^2$ along $\lambda/t$, and $\tau_{\lambda/t}$ is its Thurston metric. Under this identification, the restriction of the cosmological Gauss map to $S_t$ coincides with the retraction map
$\kappa_{\lambda/t}:Y_{\lambda/t}\to\mathbb H^2$, that is,
$$
N|_{S_t}=\kappa_{\lambda/t}\circ\Phi_t.
$$
\subsection{Constant mean curvature surfaces}\label{subsection-cmc-surfaces}
Consider a future regular domain of dependence invariant under an affine deformation of a cocompact Fuchsian group. Thanks to the work of Andersson, Barbot, Béguin and Zeghib\cite{BBZ03,BBZ07,ABBZ12}, we know that it is foliated by spacelike constant mean curvature surfaces. The mean curvature $H$ of these surfaces ranges over $(0,+\infty)$. Later, Bonsante, Seppi, and Smillie extended this result to arbitrary future regular domains of dependence \cite[Theorem A]{BonsanteSeppiSmillie2023}. They showed that for every $H \in (0,+\infty)$, there exists a unique entire (that is properly embedded and spacelike) surface of constant mean curvature (CMC) $H$ contained in $D$. Moreover, these surfaces foliate $D$ as $H$ ranges over $(0,+\infty)$. Conversely, an entire spacelike surface of constant mean curvature $H>0$ determines a unique such domain $D$, of which it is the $H$-surface in the CMC foliation explained above. In this subsection, we explain how the Gauss map relates CMC surfaces to harmonic maps. From that relation, we show that if the Gauss map extends to a $k$-quasisymmetric homeomorphism, it follows that the dual measured lamination of the domain of dependence is bounded by a constant depending only on $k$.\\
Constant mean curvature surfaces of the Minkowski space are strongly related to harmonic maps. Indeed, a spacelike surface $S\subset\mathbb{R}^{2,1}$ has constant mean curvature if and only if its Gauss map $n:S\to\mathbb{H}^2$ is harmonic with respect to the conformal structure determined by the induced metric on $S$ \cite[Theorem 10]{Milnor1983}.\\
Let $f$ be a quasi-symmetric homeomorphism of $S^1$. By Wan \cite{Wan1992}, its harmonic quasi-conformal extension is the Gauss map of a $1$ CMC surface. Once the surface is conformally parametrized, $f$ is the boundary extension of this Gauss map. Moreover, Wan \cite{Wan1992} related the geometric invariants of the CMC surface to the conformal invariants of its Gauss map, viewed as a quasiconformal harmonic map. More precisely, let $S_1$ be the spacelike $1$-CMC surface in a Minkowski domain of dependence, and denote its induced metric and Gauss map by $g$ and $n$, respectively. Choose a conformal parametrization $\Phi:\D\to S_1$. To simplify notation, we continue to write $g$ for $\Phi^*g$ and $n:\D\to\mathbb{H}^2$ for $n\circ\Phi$.
Identifying $\mathbb{H}^2$ with the Poincar\'e disk equipped with the Poincar\'e metric $4|dz|^2/(1-|z|^2)^2$, we obtain the following proposition.

\begin{proposition}[{\cite[Proposition 4]{Wan1992}}]
\label{prop-wan-curvature}
The induced metric $g$ and its Gaussian curvature $K_g$ satisfy
$$
g=\frac{4|n_z|^2}{(1-|n|^2)^2}\,|dz|^2,
\qquad
K_g=\left|\frac{n_{\bar z}}{n_z}\right|^2-1.
$$
\end{proposition}
Assume that the boundary extension $\partial n$ of $n$ is a $k$-quasisymmetric homeomorphism. Since $n$ is harmonic, it follows from Markovi\'c's work \cite{Markovic2017} (see also Section~\ref{subsection-harmonic-map}) that $n$ is $K$-quasiconformal, where $K$ depends only on $k$. Together with the identities in Proposition \ref{prop-wan-curvature}, this implies that the curvature of $S_1$ satisfies $-1 \le K_g \le -M(K) < 0$, where $M(K) > 0$ depends only on $K$. This yields a lower on the principal curvatures of $S_1$ as show the following lemma.
\begin{lemma}\label{lemma-principle-curvatures}
Let $S_1$ be an entire spacelike surface of constant mean curvature $1$, with induced metric $g$ and principal curvatures $\kappa_1,\kappa_2$. Suppose that its Gauss map $n$ is quasiconformal and that $\partial n$ is $k$-quasisymmetric. Then there exists $\varepsilon(k)>0$, depending only on $k$, such that
$$\varepsilon(k) \leq \kappa_i \leq 2 - \varepsilon(k), \qquad i = 1,2.$$
\end{lemma}
\begin{proof}
Since $S_1$ has constant mean curvature $1$, we have that $\kappa_1 + \kappa_2 = 2$. Moreover, by the Gauss equation, $\kappa_1\kappa_2 = -K_g \ge M(K) > 0$. In particular, $\kappa_1$ and $\kappa_2$ are both positive (also recall that CMC surfaces are convex), so each is less than $2$. Hence, for $i \neq j \in \{1,2\}$,

$$\kappa_i = \frac{\kappa_1\kappa_2}{\kappa_j} \ge \frac{M(K)}{2}.$$

\end{proof}
Finally, using \cite[Proposition 5.7]{BonsanteSeppi2017}, we deduce that the quasi-symmetric constant of $\partial n$, where $n$ is the Gauss map of the $1$-CMC surface, controls the Thurston norm of the lamination dual to the domain of dependence containing that surface.
\begin{proposition}\label{prop-cmc-bounded-lamination-bounded}
Let $D \subset \mathbb{R}^{2,1}$ be a domain of dependence with surjective cosmological Gauss map, and let $\lambda \in \mathcal{ML}(\mathbb{H}^2)$ be its dual measured lamination. Let $S_1$ be its $1$-CMC surface, and let $n: \mathbb{D} \to \mathbb{H}^2$ be its Gauss map, expressed in a conformal parametrization. Suppose that $n$ is a quasiconformal diffeomorphism and that $\partial n$ is $k$-quasisymmetric. Then there exists a constant $M(k) > 0$, depending only on $k$, such that
$$\|\lambda\|_{\mathrm{Th}} \leq M(k).$$
\end{proposition}
\begin{proof}
Lemma \ref{lemma-principle-curvatures} implies that the principal curvatures of $S_1$ are bounded below by a constant
$\varepsilon(k)>0$ that depends only on $k$. Then there exists $m(k) >0$ depending only on $k$ such that its shape
operator $B$ satisfies
$$
\sup_{p\in S_1}\|B^{-1}_p\|
\leq m(k).
$$
Next, we apply \cite[Proposition 5.7]{BonsanteSeppi2017} to $S_1$. Then we get that
$$
\|\lambda\|_{\mathrm{Th}}
\leq
2\sqrt{2(1+\cosh 1)}
\sup_{p\in S_1}\|B_p^{-1}\|
\leq
2m(k)\sqrt{2(1+\cosh 1)}.
$$
\end{proof}
\section{Properness of the grafting map}\label{section-gr-proper}
In this section, we prove that the grafting map is proper in the sense that the Thurston norm of $\lambda$ is controlled  by the quasisymmetric constant of $f_\lambda$.
Using the bilipschitz estimates of \cite{Belraouti2017}, we show that, if $f_\lambda$ is $k$-quasisymmetric, then the Gauss map of the $1$-CMC surface in the Minkowski domain of dependence
dual to $\lambda$, extends to a $k'$-quasisymmetric boundary homeomorphism,
where $k'$ depends only on $k$.
Proposition \ref{prop-cmc-bounded-lamination-bounded} then yields a bound on $\|\lambda\|_{\mathrm{Th}}$ depending only on $k'$,and hence only on $k$.\\
We begin by recalling the following proposition from \cite{Belraouti2017}, which compares a given $C^2$ convex spacelike Cauchy surface with the cosmological levels. The statements in \cite{Belraouti2017} are formulated in the invariant case, but their local nature, together with the density result in \cite[Section 3.1]{BonsanteSeppi2017}, allows us to extend them to our non-invariant setting. Alternatively, since we work with an approximation by cocompact surfaces, we may restrict the arguments of this section to the invariant case.
\begin{proposition}[{\cite[Propositions 5.1 and Propositions 5.4]{Belraouti2017}}]\label{prop-cosmological-flow-comparison}\label{Belraouti-estimates}
Let $D\subset\mathbb{R}^{2,1}$ be a future-complete domain of
dependence, with cosmological time $T$ and a surjective cosmological Gauss
map $N$. Let $S\subset D$ be a $C^2$ convex spacelike Cauchy
surface, with Gauss map $n:S\to\mathbb{H}^2$, and suppose that
$0<a\leq T(p)\leq b$ for every $p\in S$.
Following the cosmological flow lines defines a homeomorphism
$\Phi:\{T=b\}\to S$ which is $(b/a)^2$-quasiconformal with
respect to the induced conformal structures. Moreover, for
every $p\in\{T=b\}$,
\[
d_{\mathbb{H}^2}\bigl(N(p),n(\Phi(p))\bigr)
\leq \operatorname{arcosh}(b/a).
\]
\end{proposition}
Applying \cite[Proposition 3.3]{BelraoutiMesbahMessaci2025} to the $1$-CMC surface, we find that the constants $a,b$ of Proposition \ref{prop-cosmological-flow-comparison} can be taken to be $a=\frac{1}{2}$ and $b=1$. We therefore obtain the following lemma.
\begin{lemma}\label{lem-cmc-cosmological-comparison}
In the setting of Proposition \ref{prop-cosmological-flow-comparison},
let $S\subset D$ be the $1$-CMC surface. Then the cosmological flow
induces a $4$-quasiconformal homeomorphism $\Phi\colon\{T=1\}\to S$
such that for any $p \in \{T = 1 \}$ the following inequality holds,
$$
d_{\mathbb{H}^2}\bigl(N(p),\,n(\Phi(p))\bigr)\leq\operatorname{arcosh}(2).
$$
\end{lemma}
We now have all the ingredients needed to prove that the grafting map is proper.
\begin{proposition}\label{prop-grafting-is-proper}
For every $k\geq 1$ there exists a constant $M(k)>0$, that depends only on $k$, with the following property. If $\lambda\in\mathcal{ML}_b(\mathbb{H}^2)$ is such that the normalized boundary homeomorphism $gr(\lambda) = f_\lambda$ associated with $\lambda$ is $k$-quasisymmetric, then
$$\|\lambda\|_{\mathrm{Th}}\leq M(k).$$
\end{proposition}
\begin{proof}
Let $\lambda \in \mathcal{ML}_b(\mathbb{H}^2)$ be such that $f_\lambda$ is $k$-quasisymmetric. Denote by $S_1$ the $1$-CMC surface in the domain of dependence dual to $\lambda$, and by $n$ its Gauss map.\\
Since $\lambda$ is bounded (although we do not yet know that the bound depends only on $k$), the Gauss map $n$ is quasiconformal \cite{BonsanteSeppi2017,BonsanteSeppiSmillie2023}. Let $\Phi : \{T = 1\} \to S_1$ be the cosmological flow, which is a $4$-quasiconformal map, mentioned in Proposition \ref{Belraouti-estimates}. By Lemma \ref{lem-cmc-cosmological-comparison}, the hyperbolic distance between $N$ and $n \circ \Phi$ is bounded, so $\partial n = \partial N \circ \partial \Phi$ on the boundary. Since $\Phi$ is $4$-quasiconformal, it follows that $\partial n$ is $k'$-quasisymmetric, with $k'$ depending only on $k$.\\
Consequently, by Lemma \ref{lemma-principle-curvatures}, the principal curvatures of $S_1$ are bounded below by a positive constant depending only on $k'$, and hence only on $k$. Applying Proposition \ref{prop-cmc-bounded-lamination-bounded}, we obtain a constant $M(k) > 0$, depending only on $k$, such that
$$\|\lambda\|_{\mathrm{Th}} \le M(k),$$
which completes the proof.
\end{proof}
\section{The main theorem}\label{sec-main}
Once Proposition \ref{prop-grafting-is-proper} is established, we have all the ingredients needed to prove the surjectivity of $\mathrm{gr}: \mathcal{ML}_b(\mathbb{H}^2) \to \mathcal{T}_1$. The idea is to approximate a $k$-quasisymmetric map $f$ by equivariant uniformly quasisymmetric maps $f_n$. By the main theorem of \cite{DumasWolf2008}, each $f_n$ is realized as $gr(\lambda_n) = f_{\lambda_n}$ for some $\lambda_n\in\mathcal{ML}_b(\mathbb{H}^2)$, while Proposition \ref{prop-grafting-is-proper} yields a uniform bound on $\|\lambda_n\|_{\mathrm{Th}}$. Up to passing to a subsequence, $(\lambda_n)_{n \in \mathbb{N}}$ converges in the weak-$*$ topology to some $\lambda \in \mathcal{ML}_{b}(\mathbb{H}^2)$, and using the continuity of $gr$ proved in Proposition \ref{prop-graf-is-continous}, we obtain a bounded measured lamination $\lambda$ with $f_\lambda=f$.
\begin{theorem}
The grafting map $\mathrm{gr}\colon \mathcal{ML}_b(\mathbb{H}^2)\to\mathcal{T}_1$ is surjective.
In other words, for every normalized quasisymmetric map $f\in\mathcal{T}_1$
there exists $\lambda\in\mathcal{ML}_b(\mathbb{H}^2)$ such that $f=f_\lambda$.
\end{theorem}
\begin{proof}
Let $f\in\mathcal{T}_1$. By Proposition \ref{prop-dense-equivariant}, there
exists a sequence of normalized, uniformly quasisymmetric maps $f_n$
converging uniformly to $f$ on $S^1$. Moreover, each $f_n$ is equivariant
with respect to a pair of cocompact Fuchsian representations $\rho_n$ and
$\rho'_n$ of the fundamental group of a closed surface $S_n$ of genus at
least two.\\
Set $X_n=\mathbb{H}^2/\rho_n(\pi_1(S_n))$ and
$Y_n=\mathbb{H}^2/\rho'_n(\pi_1(S_n))$. By the main theorem of
\cite{DumasWolf2008}, there exists a measured lamination $\lambda_n$ on
$X_n$ such that $\mathrm{gr}_{\lambda_n}(X_n)=Y_n$. Its lift
$\tilde\lambda_n\in\mathcal{ML}(\mathbb{H}^2)$ to the universal cover
satisfies $f_{\tilde\lambda_n}=f_n$.\\
Since the maps $f_n$ are uniformly quasisymmetric,
Proposition \ref{prop-grafting-is-proper} yields a uniform bound on
$\|\tilde\lambda_n\|_{\mathrm{Th}}$. By compactness, after passing to a
subsequence, $\tilde\lambda_n$ converges in the weak-$*$ topology to a
bounded measured lamination $\lambda\in\mathcal{ML}_b(\mathbb{H}^2)$.
Proposition \ref{prop-graf-is-continous} then gives
$$
gr(\lambda) =f_\lambda=f,
$$
which completes the proof.
\end{proof}
\section{Smooth grafting}\label{section-smooth-grafting}
Smooth grafting was introduced by Bonsante, Mondello, and Schlenker \cite{BonsanteMondelloSchlenker2013}. Given two hyperbolic metrics $h,h^*\in\mathcal{T}(S)$, it associates to them a one-parameter family $(\mathrm{SGr}_s(h,h^*))_{s>0}$ of complex projective structures on $S$, which converges to classical grafting in a sense that will be made precise later. As will be explained in this section, composing smooth grafting with the forgetful functor $\pi\colon\mathcal{P}(S)\to\mathcal{T}(S)$ and fixing one of the two hyperbolic metrics yields a homeomorphism from $\mathcal{T}(S)$ to $\mathcal{T}(S)$. Our main aim in this section is to extend these maps from the setting of closed surfaces to that of the hyperbolic plane. We begin by recalling the construction of Bonsante, Mondello, and Schlenker \cite{BonsanteMondelloSchlenker2013} for closed surfaces.\\
Let $s>0$, and let $S$ be a closed oriented surface of genus $g\geq 2$.
Let $h,h^*\in\mathcal{T}(S)$ be two hyperbolic metrics on $S$. By the work of
Labourie \cite{labourieMinimalLagrangian1992} and Schoen
\cite{schoenMinimalLagrangian1993}, there exists a unique minimal Lagrangian
diffeomorphism $m: (S,h)\to(S,h^*)$ isotopic to the identity. Replacing
$h^*$ by $m^*h^*$, we may assume that $m=\mathrm{id}$, so that
$h^*=h(b\,\cdot,b\,\cdot)$, where $b$ is the Labourie operator
(see also Section \ref{subsection-minimal-lagrangian}). We then define the
metric $I_s$ and the bundle endomorphism $B_s$ by
$$
I_s=\cosh^2(s/2)\,h,
\qquad
B_s=-\tanh(s/2)\,b.
$$
Note that, since $b$ satisfies the Codazzi equation and $\det b=1$, the pair
$(I_s,B_s)$ satisfies the Gauss--Codazzi equations
$$
d^\nabla B_s=0,\qquad K_s=-1+\det B_s,
$$
where $\nabla$ denotes the Levi-Civita connection of $I_s$, which coincides
with that of $h$, and $K_s=-1/\cosh^2(s/2)$ is the constant Gaussian curvature of $I_s$.\\
Consequently, there
exists a unique (up to isometries of $\mathbb{H}^3$) equivariant immersion
$\sigma_s:\widetilde S\to\mathbb{H}^3$, where $\widetilde S$ denotes the
universal cover of $S$, whose induced metric and shape operator are the lifts
$\widetilde I_s$ and $\widetilde B_s$ of $I_s$ and $B_s$, respectively. Since
$\det B_s>0$, the immersion $\sigma_s$ is locally strictly convex. For
$p\in\widetilde S$, let $n_p$ denote the unit normal to $\sigma_s$ at
$\sigma_s(p)$ pointing toward the concave side. The hyperbolic Gauss map
$$
\operatorname{dev}_s\colon\widetilde S\to\partial_\infty\mathbb{H}^3\cong\mathbb{CP}^1,
$$
which sends $p$ to the endpoint at infinity of the geodesic ray starting at
$\sigma_s(p)$ with initial velocity $n_p$, is then a local diffeomorphism.\\
Pulling back the standard projective structure of $\mathbb{CP}^1$ by
$\operatorname{dev}_s$ gives a projective structure on $\widetilde S$ which, by
equivariance, descends to $S$. Its underlying conformal structure is
represented by the metric $I_s\bigl((E-B_s)\cdot,(E-B_s)\cdot\bigr)$, where $E$
denotes the identity endomorphism
\cite[Lemma 5.12]{BonsanteMondelloSchlenker2013}. This defines the smooth
grafting map
$$
\mathrm{SGr}_s\colon\mathcal{T}(S)\times\mathcal{T}(S)\to\mathcal{P}(S).
$$
Bonsante, Mondello, and Schlenker
\cite{BonsanteMondelloSchlenker2013,BonsanteMondelloSchlenker2015} showed that,
for every $s>0$, the map $\mathrm{SGr}_s$ is a homeomorphism. Thus, for each
fixed $s>0$, every complex projective structure on $S$ arises by smooth grafting
from a unique pair $(h,h^*)$. Moreover, smooth grafting converges to classical
grafting in a suitable sense. More precisely, let $h_n\to h$ in
$\mathcal{T}(S)$ and let $\theta_n>0$ with $\theta_n\to 0$. Suppose that there exists a nonzero measured lamination $\lambda$ such that
$\theta_n\,\ell_{h_n^*}(\gamma)\to i(\lambda,\gamma)$ for every closed curve
$\gamma$. Then $\mathrm{SGr}_{\theta_n}(h_n,h_n^*)\to\mathrm{Gr}_{\lambda/2}(h)$ in $\mathcal{P}(S)$.\\
As in classical grafting, consider $\pi:\mathcal{P}(S)\to\mathcal{T}(S)$ be the forgetful map. It yields that for each $s>0$ and fixed $h,h^\star\in\mathcal{T}(S)$, we can define the maps
$$
\begin{aligned}
sgr_s(\cdot,h^\star):\mathcal{T}(S)&\longrightarrow\mathcal{T}(S),
& h'&\longmapsto \pi\bigl(SGr_s(h',h^\star)\bigr),\\
sgr_s(h,\cdot):\mathcal{T}(S)&\longrightarrow\mathcal{T}(S),
& h'&\longmapsto \pi\bigl(SGr_s(h,h')\bigr).
\end{aligned}
$$
Bonsante, Mondello, and Schlenker proved the properness and the surjectivity of the previous maps.
\begin{theorem}[{\cite[Theorem 1.8]{BonsanteMondelloSchlenker2015}}]\label{smooth-grafting}
For every $s>0$ and every $h,h^\star\in\mathcal{T}(S)$, both maps $sgr_s(\cdot,h^\star)$ and $sgr_s(h,\cdot)$ are proper and surjective.
\end{theorem}
Schlenker recently extended the geometric existence results about smooth grafting to metrics of variable curvature and proved uniqueness. Precisely,
\begin{theorem}[{\cite[Theorem 1.2]{Schlenker2026}}]
Let $S$ be a closed, oriented surface of genus at least $2$, let $h$ be a smooth Riemannian metric on $S$ with curvature $K_h\in(-1,0]$, and let $c\in\mathcal{T}(S)$ be a conformal structure on $S$. There exists a unique locally convex equivariant isometric immersion of $(S,h)$ in $\mathbb{H}^3$ such that the pull-back by the hyperbolic Gauss map of the conformal structure at infinity is isotopic to $c$.
\end{theorem}
Schlenker also proved the dual statement of \cite[Theorem 1.2]{Schlenker2026}, where he showed,
\begin{theorem}[{\cite[Theorem~1.3]{Schlenker2026}}]
Let $S$ be a closed, oriented surface of genus at least $2$, let $h^*$ be a smooth Riemannian metric on $S$ with curvature $K^*<0$, and let $c\in\mathcal{T}(S)$ be a conformal structure on $S$. There exists a unique locally convex equivariant immersion of $S$ in $\mathbb{H}^3$ with third fundamental form $h^*$ such that the pull-back by the hyperbolic Gauss map of the conformal structure at infinity is isotopic to $c$.
\end{theorem}
In the smooth grafting construction, the equivariant immersion has an induced metric equal to $\cosh^2(s/2)h$ and third fundamental form equal to $\sinh^2(s/2)h^\star$. Thus, for fixed $s>0$ and a prescribed conformal structure at infinity, the first uniqueness theorem determines $h^\star$ once $h$ is fixed, and the second determines $h$ once $h^\star$ is fixed. This gives injectivity in each variable. Together with the surjectivity proved by Bonsante, Mondello, and Schlenker \cite[Theorem 1.8]{BonsanteMondelloSchlenker2015}, this yields the following theorem.
\begin{theorem}[{\cite[Corollary 1.9]{Schlenker2026}}]\cite[Theorem 1.8]{BonsanteMondelloSchlenker2015}
For every $s>0$ and all $h,h^\star\in\mathcal{T}(S)$, the maps
$sgr_s(h,\cdot):\mathcal{T}(S)\to\mathcal{T}(S)$ and
$sgr_s(\cdot,h^\star):\mathcal{T}(S)\to\mathcal{T}(S)$
are homeomorphisms.
\end{theorem}
\subsection{Smooth grafting in the universal Teichm\"uller space}\label{subsection-smooth-grafting-universal}
Our aim in this section is to extend Theorem \ref{smooth-grafting} to the universal cover. We begin by constructing a map $sg_s: \mathcal{T}_1 \to \mathcal{T}_1$ which extends the smooth grafting from closed surfaces to the hyperbolic plane.\\
Let $f:S^1\to S^1$ be a normalized quasisymmetric homeomorphism. By \cite{bonsanteSchlenkerMinimalLagrangian2010}, $f$ admits a unique quasiconformal minimal Lagrangian extension $m:\mathbb{H}^2\to\mathbb{H}^2$. Denote by $b:T\mathbb{H}^2\to T\mathbb{H}^2$ the Labourie operator associated with $m$, so that $m^*h=h(b\cdot,b\cdot)$, where $h$ is the hyperbolic metric on $\mathbb{H}^2$. Since $f$ is quasisymmetric, it follows the existence of $\epsilon > 0$ that depends only on the quasi-symmetric constant of $f$ such that the eigenvalues of $b$ are in the interval $[\epsilon, \frac{1}{\epsilon}]$. As in the invariant case, for each $s>0$, set
$$
I_s=\cosh^2(s/2)h,
\qquad B_s=-\tanh(s/2)b.
$$
Again as in the invariant case, the pair $(I_s,B_s)$ satisfies the Gauss-Codazzi equations and therefore determines an immersion $\sigma_s:\D\to\mathbb{H}^3$, unique up to isometry of $\mathbb{H}^3$. It also follows that the hyperbolic Gauss map defines a developing map $\operatorname{dev}_s:\D\to\mathbb{CP}^1$. Pulling back the standard projective structure of $\mathbb{CP}^1$ by $\operatorname{dev}_s$ gives a complex projective structure on $\D$, whose underlying conformal structure is represented by
$$
g_s=I_s((E-B_s)\cdot,(E-B_s)\cdot).
$$
The bounds on the eigenvalues of $b$ imply that $\mathrm{id}:(\D,g_s)\to(\D,h)$ is quasiconformal. In particular, $(\D,g_s)$ admits a conformal uniformization by the disc.
\begin{definition}
Let $s>0$ and consider the identity $id : (\mathbb{D}, g_s) \to (\mathbb{D}, h)$. We define the smooth grafting map
\begin{align*}
sgr_s : \mathcal{T}_1 &\longrightarrow \mathcal{T}_1 \\
f &\longmapsto f_s,
\end{align*}
where $f_s$ is the boundary extension of the conformal uniformization $u_s : (\mathbb{D}, h) \to (\mathbb{D}, g_s)$, normalized so that $f_s$ fixes $0$, $1$ and $\infty$.
\end{definition}
\subsection{Smooth grafting is continuous}\label{subsection-smooth-grafting-continous}
In this subsection we show that $sgr_s$, for any $s>0$, is continuous in the following sense,
\begin{proposition}\label{prop-smooth-grafting-continous}
Let $s>0$, and let $f_n$ be a sequence of $k$-quasi-symmetric homeomorphisms converging in the $C^0$ topology of $S^1$ to a $k$-quasi-symmetric homeomorphism $f$. Then $sgr_s(f_n)$ converges to $sgr_s(f)$ in the $C^0$ topology of $S^1$.
\end{proposition}
\begin{proof}
Let $m_n$ and $m$ be the quasiconformal minimal Lagrangian extensions of $f_n$ and $f$, respectively, and let $b_n$ and $b$ be their Labourie operators. Since $f_n$ converge to $f$ uniformly on $S^1$ with a uniform quasisymmetric constant, $m_n$ converge to $m$ smoothly uniformly on compact subsets of $\D$, and therefore $b_n$ also converge to $b$ smoothly uniformly on compact subsets as well. Recall also that since $f_n$ and $f$ are uniformly quasi-symmetric, there exists $\epsilon > 0$ such that the eigenvalues of $b_n$ and $b$ are in $(\epsilon,\frac{1}{\epsilon})$.\\
For simplicity, write $t=\tanh(\frac{s}{2})$ and recall that $h$ denotes the hyperbolic metric on $\mathbb{H}^2$. Then the conformal structure on the disc used to define $gr_s(f_n)$ (resp.\ $gr_s(f)$) is represented by the metric $g_n=h(E+tb_n,E+tb_n)$ (resp.\ $g=h(E+tb,E+tb)$). Since $b_n$ converges to $b$ smoothly uniformly on compact subsets, it follows that $g_n$ converges to $g$ smoothly uniformly on compact subsets.\\
Let $u_n:\D\to(\D,g_n)$ (resp.\ $u:\D\to(\D,g)$) be the conformal uniformization. Since the eigenvalues of $b_n$ and $b$ are bounded above and away from zero by constants depending only on $k$, the identity maps $id:\D\to(\D,g_n)$ and $id:\D\to(\D,g)$ are uniformly quasi-conformal. Thus $u_n$ and $u$ are $K$-quasi-conformal for some $K$ depending only on $k$ when viewed as maps from $\D$ to $\D$. We normalize the uniformization maps $u_n$ and $u$ so that their boundary extensions fix $\{0,1,\infty\}$. By definition, $\partial_{\infty} u_n=sgr_s(f_n)$ (resp.\ $\partial_{\infty} u=sgr_s(f)$), where $\partial_{\infty} F$ denotes the boundary extension of $F$ to $S^1$ for a general quasi conformal map $F: \D \to \D$.\\
Since the maps $u_n$ are uniformly quasi-conformal and normalized, there is a subsequence of $u_n$ converging uniformly on compact subsets to a quasi-conformal homeomorphism $v$. Since $g_n$ converges to $g$ smoothly on compact subsets, the Beltrami coefficients of $u_n$ converge uniformly on compact subsets to that of $u$. It follows that $v=u$.\\
From that, it follows that $\partial u_n = sgr_s(f_n)$ converges uniformly to $\partial u = sgr_s(f)$ on $S^1$.
\end{proof}
\subsection{Smooth grafting is proper}\label{subsection-smooth-grafting-is-proper}
As for grafting (see Section~\ref{section-gr-proper}), we establish properness of $sgr_s$ in the sense that, for each fixed $s>0$, the quasisymmetry constant of $sgr_s(f)$ controls that of $f$. We make this precise in the following proposition.
\begin{proposition}\label{prop-smooth-grafting-proper}
For every $k>1$ and $s>0$, there exists $k'>1$, depending only on $k$ and $s$, such that for every $f\in\mathcal{T}_1$, if $sgr_s(f)$ is $k$-quasi-symmetric, then $f$ is $k'$-quasi-symmetric.
\end{proposition}
To show Proposition \ref{prop-smooth-grafting-proper}, we will show that if $sgr_s(f)$ is $k$ quasi-symmetric, then the eigenvalues of $b$ are bounded, where $b$ is the Labourie operator of the minimal Lagrangian extention of $f$ (see Section \ref{subsection-minimal-lagrangian}).\\
We first recall the notion of the center, following \cite[Section 1.6]{BonsanteMondelloSchlenker2013}.
Let $f\in\mathcal{T}_1$, let $m:(\D,h)\to(\D,h)$ be its minimal Lagrangian extension, and let $b$ be the associated Labourie operator. Set $h^\star=m^*h=h(b\cdot,b\cdot)$.

\begin{definition}\label{def-center}
The center of the pair $(h,h^\star)$ is the conformal structure $c$ on $\D$ defined by
$$
c=[h+h^\star]=[h(b\cdot,\cdot)]=[h((E+b)\cdot,(E+b)\cdot)].
$$
\end{definition}
These conformal classes coincide because $\det b=1$, then $E+b^2=(\operatorname{tr}b)b$ and $(E+b)^2=(2+\operatorname{tr}b)b$.\\
Recall that the eigenvalues of $b$ are bounded, what implies that the maps from $id:(\D,c) \to (\D,h)$ and $id:(\D,c) \to (\D,h^\star)$ are quasi-conformal with a constant depending on the quasi-symmetric constant of $f$ only. In fact, that two maps are also harmonic.
\begin{proposition}\cite[Theorem 1.10]{BonsanteMondelloSchlenker2013}\label{prop-center-is-harmonic}
The maps $id: (\D,c) \to (\D,h)$ and $id: (\D,c) \to (\D,h^*)$ are harmonic and have opposite Hopf differentials.
\end{proposition}
The properness of smooth grafting stated in Proposition \ref{prop-smooth-grafting-proper} relies on the following lemma (see also \cite[Section 6.2]{BonsanteMondelloSchlenker2015}).
\begin{lemma}\label{lemma-pre-sgr-proper}
Let $s>0$, let $b$ be a bounded Labourie operator on $\mathbb{D}$, and set
$B_s=-\tanh(s/2)\,b$. Assume that the identity map
$$
id:(\mathbb{D},h((E-B_s)\cdot,(E-B_s)\cdot) \to (\mathbb{D},h)
$$
extends, after uniformization, to a $k$-quasisymmetric map of $S^1$. Then the
eigenvalues of $b$ are bounded above and bounded away from zero by constants
depending only on $k$ and $s$.
\end{lemma}
\begin{proof}
Let $h'$ be the hyperbolic metric on $\mathbb{D}$ conformal to
$h((E-B_s)\cdot,(E-B_s)\cdot)$. By the discussion above (see
Definition \ref{def-center} and Proposition \ref{prop-center-is-harmonic}),
$c=[h(b\cdot,\cdot)]$ is the center of $(\mathbb{D},h)$ and
$(\mathbb{D},h(b\cdot,b\cdot))$. In particular, the identity map
$id: (\mathbb{D},h(b\cdot,\cdot))\to(\mathbb{D},h)$ is harmonic.\\
Let $\lambda\geq1$ and $\lambda^{-1}$ denote the eigenvalues of $b$ (at each
point of $\mathbb{D}$). The Beltrami coefficient $\mu$ of
$$
id: (\mathbb{D},h(b\cdot,\cdot))\to(\mathbb{D},h')
$$
satisfies
$$
|\mu|=e^{-s}\,\frac{\lambda-1}{\lambda+1}\leq e^{-s}<1 .
$$
Hence this map is $K$-quasiconformal with $K=\frac{1+e^{-s}}{1-e^{-s}}$, which
depends only on $s$. Consequently, it extends to a $k'$-quasisymmetric map of
$S^1$, where $k'$ depends only on $s$.\\
By assumption, the identity map $(\mathbb{D},h')\to(\mathbb{D},h)$ extends to a
$k$-quasisymmetric map. It is the composition of
$id: (\mathbb{D},h')\to(\mathbb{D},h(b\cdot,\cdot))$ with
$id: (\mathbb{D},h(b\cdot,\cdot))\to(\mathbb{D},h)$. Therefore
$id: (\mathbb{D},h(b\cdot,\cdot))\to(\mathbb{D},h)$, extends to a $k''$-quasisymmetric map, where $k''$ depends only on $k$ and $s$.\\
Note that $\mathrm{id}\colon(\mathbb{D},h(b\cdot,\cdot))\to(\mathbb{D},h)$ is a
harmonic quasiconformal map whose boundary extension is $k''$-quasisymmetric.
By the harmonic extension estimate (see Section \ref{subsection-harmonic-map}),
its Beltrami coefficient is bounded by a constant $m(k'')<1$ depending
only on $k''$. On the other hand, this Beltrami coefficient has norm equals to
$\frac{\lambda-1}{\lambda+1}$. Therefore $\lambda$ is bounded in function of $k''$ which depends on $k$ only.\\
Thus the eigenvalues $\lambda,\lambda^{-1}$ of $b$ are bounded above and
bounded away from zero by constants depending only on $k$ and $s$.
\end{proof}
We conclude this section with the proof of Proposition \ref{prop-smooth-grafting-proper}, which establishes the properness of $\mathrm{sgr}_s$ in the required sense.
\begin{proof}
Let $m$ be the minimal Lagrangian extension of $f$, and let $b$ be its Labourie operator. Lemma \ref{lemma-pre-sgr-proper} implies that if $sgr_s(f)$ is $k$-quasisymmetric, then the eigenvalues of $b$ are bounded above and away from zero by constants depending only on $s$ and $k$. It follows that $m$ is quasiconformal with a constant depending only on $s$ and $k$. Then, its boundary extension $f$ is $k'$-quasisymmetric, where $k'$ depends only on $s$ and $k$.
\end{proof}
\subsection{The main theorem}\label{subsection-smooth-grafting-main-theorem}
The proof of the main theorem, namely the surjectivity of $\mathrm{sgr}_s\colon\mathcal{T}_1\to\mathcal{T}_1$, proceeds by approximation. We approximate a given quasisymmetric map $f$ by equivariant maps $f_n$ with a uniform quasisymmetry bound. By surjectivity in the equivariant case, each $f_n$ lies in the image of $\mathrm{sgr}_s$. Properness and continuity of $\mathrm{sgr}_s$ (Propositions \ref{prop-smooth-grafting-proper} and \ref{prop-smooth-grafting-continous}) then show that $f$ lies in the image as well.
\begin{theorem}
For any $s>0$, the map $sgr_s:\mathcal{T}_1\to\mathcal{T}_1$ is surjective.
\end{theorem}
\begin{proof}
Let $f\in\mathcal{T}_1$ be a $k$-quasi-symmetric map, and let $s>0$. By Lemma \ref{prop-dense-equivariant}, there exists a sequence $f_n$ of uniformly quasi-symmetric homeomorphisms that are equivariant and converge to $f$ in the $C^0$ topology of $S^1$. Since $sgr_s$ is surjective on closed hyperbolic surfaces, there exist $f'_n\in\mathcal{T}_1$ such that $sgr_s(f'_n)=f_n$. Since the maps $f_n$ are uniformly quasi-symmetric, Proposition \ref{prop-smooth-grafting-proper} implies that the maps $f'_n$ are also uniformly quasi-symmetric. It follows that, up to extracting a subsequence, $f'_n$ converges to a quasi-symmetric map $f'$ in the $C^0$ topology of $S^1$. Then Proposition \ref{prop-smooth-grafting-continous} implies that $sgr_s(f')=f$.
\end{proof}
\section{Grafting on infinite type complete hyperbolic surfaces}\label{section-infinite-type}
In this section, we introduce conformal grafting for any complete hyperbolic surfaces without boundary and without cusps, not necessarily closed or finite area. Then we show that as a consequence of Proposition \ref{prop-grafting-is-proper}, bounded measured laminations acts transitively via grafting on the quasi-conformal Teichm\"uller space of that surface. Unlike the case of closed surfaces, infinite type surfaces might carry different Teichmüller spaces \cite{AlessandriniLiuPapadopoulosSu2012}. These Teichmüller spaces are known under different names and they do not coincide in general. Even when they coincide as sets, they might have different topologies (see \cite{Shiga}).\\
In this section we are particularly interested in the quasi-conformal Teichmüller space. First, consider a surface $S$ of infinite type without boundary. Then, consider $X_0 = (S,h_0)$, a complete hyperbolic surface structure on $S$ without cusps. We start by defining the quasi-conformal Teichmüller space $\mathcal{T}_{QC}(X_0)$ of $X_0$, and then we explain that it depends on the base point $X_0$. We then define the quasi-conformal Teichmüller space $\mathcal{T}_{QC}(S)$ of $S$.
\begin{definition}
The quasi-conformal Teichmüller space of $X_0 = (S,h_0)$, denoted by $\mathcal{T}_{QC}(X_0)$, is the space of complete hyperbolic metrics $X = (S,h)$ on $S$ for which there exists a quasi-conformal homeomorphism $(S,h_0)\to(S,h)$ isotopic to the identity, up to isotopy. That is, two such metrics $h_1$ and $h_2$ are identified if there is an isometry $(S,h_1)\to(S,h_2)$ isotopic to the identity.
\end{definition}
Again, unlike in the closed surfaces setting, the quasi-conformal Teichmüller space depends on the base point $X_0$ and not only on the topology of the surface. Indeed, one can find two complete hyperbolic metrics $X, X'$ without cusps such that no quasi-conformal map sends one to the other (see \cite[Section 4]{PapadopoulosII}). We therefore define the quasi-conformal Teichmüller space of $S$, denoted $\mathcal{T}_{QC}(S)$, to be the union of $\mathcal{T}_{QC}(X_0)$ over all complete hyperbolic representatives $X_0$ without cusps.
\begin{definition}
We define the quasi-conformal Teichmüller space of $S$, denoted $\mathcal{T}_{QC}(S)$, to be

$$\mathcal{T}_{QC}(S) := \bigcup_{X_0 \in \mathcal{R}} \mathcal{T}_{QC}(X_0),$$

where $\mathcal{R}$ is a set of representatives of the complete hyperbolic metrics on $S$ without cusps, taken up to quasi-conformal equivalence.
\end{definition}
Our aim in the next sections is to introduce grafting (resp. smooth grafting) on these surfaces. Before doing so, we need to look a bit deeper into $\mathcal{T}_{QC}(X_0)$. A crucial observation is that two complete hyperbolic structures on $S$, denoted $X_0 = \mathbb{H}^2/\Gamma$ and $X = \mathbb{H}^2/\Gamma_X$, where $\Gamma$ and $\Gamma_X$ are Fuchsian groups, are quasi-conformally equivalent if and only if there exists a $(\Gamma,\Gamma_X)$-equivariant quasi-symmetric map of $\partial\mathbb{H}^2$. This allows us to approximate such surfaces by cocompact ones, in a suitable sense (see the next subsection).
\subsection{Approximation by cocompact surfaces}\label{subsection-approximation-infinite-type-by-compact}
Let $X_0$ be a complete hyperbolic surface without boundary, and let $X \in \mathcal{T}_{QC}(X_0)$. Identify $X_0 = \mathbb{H}^2/\Gamma$ and $X = \mathbb{H}^2/\Gamma_X$, where $\Gamma$ and $\Gamma_X$ are Fuchsian groups. the condition $X \in \mathcal{T}_{QC}(X_0)$ is equivalent to the existence of a $(\Gamma,\Gamma_X)$-equivariant quasi-conformal map $\tilde F: \mathbb{H}^2 \to \mathbb{H}^2$, and hence equivalent to the existence of a $(\Gamma,\Gamma_X)$ equivariant quasi-symmetric map $f: S^1 \to S^1$. Our aim in this subsection is to approximate such an $f$ by a sequence of uniformly quasi-symmetric maps $f_n$, where each $f_n$ is equivariant with respect to a pair of cocompact Fuchsian groups $(\Gamma_n,\Gamma'_n)$. Moreover, we require $\Gamma_n$ to converge geometrically to $\Gamma$. In some sense, this means that the points of $\mathcal{T}_{QC}(X_0)$ can be approximated by points of Teichmüller spaces of closed surfaces. More precisely we show that
\begin{lemma}\label{lemma-geometric-quasisymmetric-Approximation}
Let $X_0 = \mathbb{H}^2/\Gamma$ be a complete hyperbolic surface without boundary and without cusps, let $X = \mathbb{H}^2/\Gamma_X \in \mathcal{T}_{QC}(X_0)$, and let $f: S^1 \to S^1$ be a $(\Gamma,\Gamma_X)$-equivariant quasi-symmetric homeomorphism. Then there exist cocompact Fuchsian groups $\Gamma_n$ and $\Gamma'_n$, and uniformly quasi-symmetric homeomorphisms $f_n: S^1 \to S^1$ which are $(\Gamma_n,\Gamma'_n)$ equivariant, such that $\Gamma_n$ converges geometrically to $\Gamma$ and $f_n \to f$ uniformly on $S^1$.
\end{lemma}
A main ingredient in the proof of Lemma \ref{lemma-geometric-quasisymmetric-Approximation} is the fact that finitely generated Fuchsian groups are locally extended residually finite (LERF) (see \cite[Section 1]{Scott} for the definition and \cite[Theorem 3.2]{Scott} for a proof). With this in hand, we start by approximating the Fuchsian group $\Gamma$ (where $X_0 = \mathbb{H}^2/\Gamma$) by an increasing sequence of finitely generated subgroups $H_n$ satisfying $\bigcup_{n \in \mathbb{N}} H_n = \Gamma$. Next, we observe that the quotient of the convex hull of the limit set of each $H_n$ is a compact surface with geodesic boundary (see \cite[Section 3]{Sullivan}). Doubling this quotient along its boundary yields a closed surface, which shows that $H_n$ is a subgroup of a cocompact Fuchsian group $\Gamma_n$. Finally, we use the LERF property mentioned above to construct the relevant cocompact Fuchsian groups $\Gamma'_n$, and we show that they satisfy Lemma \ref{lemma-geometric-quasisymmetric-Approximation}. Combining \cite[Theorem 3.2]{Scott} with \cite[Lemma 1.4]{Scott}, we obtain the following lemma.
\begin{lemma}\label{lemma-finite-cover-embedding}
Let $G$ be a finitely generated torsion-free Fuchsian group, and let $H \leq G$ be a finitely generated subgroup. Then for every compact subset $K \subset \mathbb{H}^2/H$, there exists a subgroup $H'$ with $H \leq H' \leq G$ of finite index in $G$, such that the natural projection $p: \mathbb{H}^2/H \to \mathbb{H}^2/H'$ restricts to an embedding on $K$. In particular, $\mathbb{H}^2/H'$ is a finite cover of $\mathbb{H}^2/G$.
\end{lemma}
In what follows, recall that $X_0 = \mathbb{H}^2/\Gamma$ and let $H_n \leq \Gamma$ be an increasing sequence of finitely generated Fuchsian groups such that $\Gamma = \bigcup_{n \in \mathbb{N}} H_n$, we will recall the fact that $H_n$ is a subgroup of a cocompact Fuchsian group $\Gamma_n$ by doubling the convex core of $H_n$, precisely we show that
\begin{lemma}\label{Doubling-lemma}
Let $H$ be a finitely generated, non-elementary, torsion-free
Fuchsian group without parabolic elements. Then there exists
a cocompact torsion-free Fuchsian group $G$ such that $H\leq G$.
\end{lemma}
\begin{proof}
Recall that for a finitely generated Fuchsian group $H$ without parabolic elements, the quotient $C(\Lambda) = CH(\Lambda)/H$ of the convex hull of its limit set $\Lambda$ is compact and bounded by closed geodesics (see for example \cite[Section 3]{Sullivan}). By a doubling argument, $C(\Lambda)$ embeds in a closed hyperbolic surface $\mathbb{H}^2/G$, and we may choose $G$ so that $H \leq G$.
\end{proof}
It follows by Lemma \ref{Doubling-lemma}, each $H_n$ is a subgroup of a cocompact Fuchsian group $\Gamma_n$. However, there is no reason for $\Gamma_n$ to converge geometrically to $\Gamma$.To handle this, we apply Lemma \ref{lemma-finite-cover-embedding} to the compact set $\pi_n(B(o,n)) \subset \mathbb{H}^2/\Gamma_n$, where $\pi_n : \mathbb{H}^2 \to \mathbb{H}^2/\Gamma_n$ is the natural projection and $B(o,n)$ is the ball of radius $n$ centered at $o$. This gives the relevant sequence of cocompact Fuchsian groups $\Gamma'_n$.
\begin{lemma}\label{lemma-Gamma-prime}
Let $H_n \leq \Gamma_n$ be the groups constructed above. Then there exists a sequence of Fuchsian groups $\Gamma'_n$ with $H_n \leq \Gamma'_n \leq \Gamma_n$, where $\Gamma'_n$ has finite index in $\Gamma_n$, with the following property. Let $\pi_n: \mathbb{H}^2 \to \mathbb{H}^2/H_n$ and $p_n: \mathbb{H}^2/H_n \to \mathbb{H}^2/\Gamma'_n$ be the natural projections, let $o \in \mathbb{H}^2$ be a fixed point, and let $\overline{B}(o,n)$ be the closed hyperbolic ball of center $o$ and radius $n$. Then the restriction of $p_n$ to $\pi_n(\bar{B}(o,n))$ is an embedding. As a consequence, $\Gamma'_n$ converges geometrically to $\Gamma$.
\end{lemma}
\begin{remark}\label{remark-Gamma-prime}
The groups $\Gamma'_n$ are cocompact. Indeed, $\Gamma_n$ is cocompact, and since $\mathbb{H}^2/\Gamma_n$ is a closed surface, and $\Gamma'_n$ has finite index in $\Gamma_n$, so $\mathbb{H}^2/\Gamma'_n$ is a finite cover of a closed surface, hence it is itself a closed surface.
\end{remark}
\begin{proof}
Since $\pi_n(\overline{B}(o,n))$ is a compact subset of $\mathbb{H}^2/H_n$, Lemma \ref{lemma-finite-cover-embedding} gives a finite-index subgroup $\Gamma'_n \leq \Gamma_n$ containing $H_n$ such that the projection $p_n: \mathbb{H}^2/H_n \to \mathbb{H}^2/\Gamma'_n$ restricts to an embedding on $\pi_n(\overline{B}(o,n))$.\\
To prove that $\Gamma'_n$ converges geometrically to $\Gamma$, we must show two things. First, that for every $\gamma \in \Gamma$ there is a sequence $\gamma'_n \in \Gamma'_n$ converging to $\gamma$, and that the limit in $\mathrm{PSL}_2(\mathbb{R})$ of any convergent subsequence $\gamma'_{n_k} \in \Gamma'_{n_k}$ belongs to $\Gamma$.\\
For the first point, recall that $\bigcup_{n\in\mathbb{N}} H_n = \Gamma$, the sequence $(H_n)$ is increasing, and that $H_n \leq \Gamma'_n$. Hence for every $\gamma \in \Gamma$ there is $n_0$ such that $\gamma \in H_{n} \leq \Gamma'_{n}$ for all $n \geq n_0$, and we can take $\gamma'_n = \gamma$ for $n \geq n_0$.\\
For the second point, we first show that if $\gamma'_n \in \Gamma'_n$ satisfies $d(o,\gamma'_n o) \leq n$, then $\gamma'_n \in H_n$. Indeed, recall that the restriction of $p_n$ to $\pi_n(\overline{B}(o,n))$ is an embedding and that $p_n \circ \pi_n\colon \mathbb{H}^2 \to \mathbb{H}^2/\Gamma'_n$ is the natural projection. Since $\gamma'_n \in \Gamma'_n$, we have $p_n(\pi_n(o)) = p_n(\pi_n(\gamma'_n o))$. Both $o$ and $\gamma'_n o$ lie in $\overline{B}(o,n)$, and $p_n$ is injective on $\pi_n(\overline{B}(o,n))$, so $\pi_n(o) = \pi_n(\gamma'_n o)$. Thus $\gamma'_n \in H_n$. Now let $\gamma'_{n_k} \in \Gamma'_{n_k}$ be a subsequence converging to $\gamma$ in $\mathrm{PSL}_2(\mathbb{R})$. Then $d(o,\gamma'_{n_k} o) \to d(o,\gamma o)$, so this sequence is bounded, and in particular $d(o,\gamma'_{n_k} o) \leq n_k$ for $n_k$ large enough. By the claim above, $\gamma'_{n_k} \in H_{n_k} \leq \Gamma$ for $n_k$ large. Since $\Gamma$ is closed in $\mathrm{PSL}_2(\mathbb{R})$, we conclude that $\gamma \in \Gamma$.
\end{proof}
The main statement of this subsection is a direct consequence of the next Proposition. Recall that we denote $X_0 = \mathbb{H}^2/\Gamma$ and $X \in \mathcal{T}_{QC}(X_0)$.
\begin{proposition}\label{prop-quasi-conformal-geometric}
Let $\tilde F\colon \mathbb{H}^2 \to \mathbb{H}^2$ be a $(\Gamma,\Gamma_X)$-equivariant $K$-quasi-conformal map. Then there exist sequences of cocompact Fuchsian groups $\Gamma'_n$ and $\Gamma''_n$, and $K$-quasi-conformal maps $\tilde F_n\colon \mathbb{H}^2 \to \mathbb{H}^2$ that are $(\Gamma'_n,\Gamma''_n)$-equivariant, such that $\Gamma'_n$ converges geometrically to $\Gamma$ and $\tilde F_n$ converges to $\tilde F$ uniformly on compact subsets of $\mathbb{H}^2$.
\end{proposition}
\begin{proof}
Denote by $\tilde\mu$ the Beltrami coefficient of $\tilde F$, which is $\Gamma$-invariant, and set $k = \|\tilde\mu\|_\infty = \frac{K-1}{K+1}$. Let $H_n \leq \Gamma$ and $\Gamma'_n$ be the groups given by Lemma \ref{lemma-Gamma-prime}. Since $\tilde\mu$ is $\Gamma$-invariant, it is also $H_n$-invariant, hence it descends to a Beltrami coefficient $\mu_n$ on $\mathbb{H}^2/H_n$. Let $\pi_n: \mathbb{H}^2 \to \mathbb{H}^2/H_n$ and $p_n: \mathbb{H}^2/H_n \to \mathbb{H}^2/\Gamma'_n$ be the natural projections, and recall that $p_n$ restricts to an embedding on $\pi_n(\overline{B}(o,n))$. Let $\mu'_n$ be the Beltrami coefficient on $\mathbb{H}^2/\Gamma'_n$ which is equal to $(p_n)_*\mu_n$ on $p_n(\pi_n(\overline{B}(o,n)))$ and equal to zero elsewhere. Let $\tilde\mu_n$ be the lift of $\mu'_n$ to $\mathbb{H}^2$. Then $\tilde\mu_n$ is $\Gamma'_n$-invariant and coincides with $\tilde\mu$ on $B(o,n)$. Moreover, $\|\tilde\mu_n\|_\infty \leq \|\tilde\mu\|_\infty = k$, since $\tilde\mu_n$ is either equal to $\tilde\mu$ or zero at every point. Let $\tilde F_n$ be the quasi-conformal map with Beltrami coefficient $\tilde\mu_n$, normalized to agree with $\tilde F$ at three fixed points of $S^1$. Then $\tilde F_n$ is $K$-quasi-conformal, and since $\tilde\mu_n$ is $\Gamma'_n$-invariant, $\Gamma''_n := \tilde F_n \Gamma'_n \tilde F_n^{-1}$ is a Fuchsian group, cocompact because it is quasi-conformally conjugate to $\Gamma'_n$. Thus $\tilde F_n$ is $(\Gamma'_n,\Gamma''_n)$-equivariant and descends to a quasi-conformal map $\mathbb{H}^2/\Gamma'_n \to \mathbb{H}^2/\Gamma''_n$. Since $\tilde\mu_n = \tilde\mu$ on $B(o,n)$, it follows that $\tilde\mu_n$ converge to $\tilde\mu$ uniformly on compact subsets, so $\tilde F_n$ converge to $\tilde F$ uniformly on compact subsets. Finally, $\Gamma'_n$ converges geometrically to $\Gamma$ by Lemma \ref{lemma-Gamma-prime}.
\end{proof}
Then we can deduce the main statement of this subsection, in what follows the proof of Lemma \ref{lemma-geometric-quasisymmetric-Approximation}.
\begin{proof}
Let $\tilde F$ be a quasi-conformal extension of $f$, which is quasi-conformal and $(\Gamma,\Gamma_X)$-equivariant (for example the harmonic extension Section \ref{subsection-harmonic-map} or the Douady-earl extension \cite{DouadyEarle1986}). Then apply Proposition \ref{prop-quasi-conformal-geometric} to $\tilde F$ and set $f_n = \partial\tilde F_n$ the extension of $\tilde F_n$ to $S^1$. The maps $\tilde F_n$ are uniformly quasi-conformal and equivariant, so the $f_n$ are uniformly quasi-symmetric and $(\Gamma'_n,\Gamma''_n)$-equivariant. Since $\tilde F_n$ converge to $\tilde F$ on compact subsets, and the family is uniformly quasi-conformal and normalized, it follows that $f_n$ converge to $f$ uniformly on $S^1$ (see \cite[Lemma 4.8]{BDMS21}).
\end{proof}

\subsection{Conformal grafting on complete hyperbolic surfaces}\label{subsection-conformal-grafting-on-infinite-type}
In this subsection, we show how our conformal grafting map $gr: \mathcal{ML}_b(\mathbb{H}^2) \to \mathcal{T}_1$ induces a conformal grafting map $gr: \mathcal{ML}_b(X_0) \to \mathcal{T}_{QC}(X_0)$. Here $\mathcal{ML}_b(X_0)$ denotes the space of bounded measured laminations on $X_0$, that is, those whose lift to $\mathbb{H}^2$ is bounded. We then use the properness of $gr$ (in the sense of Proposition \ref{prop-grafting-is-proper}) together with Lemma \ref{lemma-geometric-quasisymmetric-Approximation} to deduce that $gr: \mathcal{ML}_b(X_0) \to \mathcal{T}_{QC}(X_0)$ is surjective. We follow a strategy similar to the proof for $gr: \mathcal{ML}_b(\mathbb{H}^2) \to \mathcal{T}_1$. We construct a lamination $\tilde\lambda$ such that $gr(\tilde\lambda)$ is a $(\Gamma,\Gamma_X)$-equivariant quasi-symmetric map, where $X_0 = \mathbb{H}^2/\Gamma$ and $X = \mathbb{H}^2/\Gamma_X$. Then Lemma \ref{lemma-geometric-quasisymmetric-Approximation} ensures that the resulting lamination $\tilde\lambda$ descends to $X_0$.\\
We first show that grafting preserves the quasi-conformal component, that is, it yields a map $\mathrm{gr}: \mathcal{ML}_b(X_0) \to \mathcal{T}_{QC}(X_0)$.\\
We begin with the precise construction of grafting on $X_0$. Write $X_0 = \mathbb{H}^2/\Gamma$, where $\Gamma$ is a Fuchsian group. Let $\lambda \in \mathcal{ML}_b(X_0)$ be a bounded measured lamination on $X_0$, and let $\tilde\lambda$ be its lift to $\mathbb{H}^2$. As discussed in Section \ref{section-grafting-descreption}, grafting $\mathbb{H}^2$ along $\tilde\lambda$ yields a projective disc $Y_{\tilde\lambda}$, and let $\kappa\colon Y_{\tilde\lambda} \to \mathbb{H}^2$ be the retraction map. Since $\tilde\lambda$ is bounded, $Y_{\tilde\lambda}$ is conformally equivalent to the unit disc $\mathbb{D}$. Since $\tilde\lambda$ is invariant under $\Gamma$, every $\gamma \in \Gamma$ induces a projective automorphism $\hat\gamma$ of $Y_{\tilde\lambda}$ satisfying $\gamma \circ \kappa = \kappa \circ \hat\gamma$. Let $\hat\Gamma$ denote the image group of $\Gamma$ under the correspondence $\gamma \mapsto \hat\gamma$. The quotient
$$\mathrm{Gr}_\lambda = Y_{\tilde\lambda}/\hat\Gamma$$
is then a projective structure on $S$. Composing with the forgetful map $\pi\colon \mathcal{P}(S) \to \mathcal{T}(S)$, we obtain a conformal structure on $S$, denoted $\mathrm{gr}_\lambda(X_0)$. In the next proposition, we show that for any bounded measured lamination $\lambda \in \mathcal{ML}_b(X_0)$, the grafted surface $\mathrm{gr}_\lambda(X_0)$ belongs to the component $\mathcal{T}_{QC}(X_0)$.
\begin{proposition}\label{prop-stay-in}
Let $X_0$ be a complete hyperbolic surface without boundary, and let $\lambda \in \mathcal{ML}_b(X_0)$ be a bounded measured lamination. Then there exists a quasi-conformal map $F:X_0 \to gr_\lambda(X_0)$ homotopic to the identity. In other words $gr_\lambda(X_0) \in \mathcal{T}_{QC}(X_0)$.
\end{proposition}
\begin{proof}
Let $\Gamma$ and $\Gamma'$ be Fuchsian groups such that $X_0 = \mathbb{H}^2/\Gamma$ and $\mathrm{gr}_\lambda(X_0) = \mathbb{H}^2/\Gamma'$. Let $\tilde\lambda$ be a lift of $\lambda$ to $\mathbb{H}^2$. By construction, the quasi-symmetric map $\mathrm{gr}(\tilde\lambda) = f_{\tilde\lambda}$ is equivariant with respect to $\Gamma$ and $\Gamma'$. Let $F: \mathbb{D} \to \mathbb{D}$ be a conformally natural extension of $f_{\tilde\lambda}$, for example the Douady--Earle extension \cite{DouadyEarle1986} or the harmonic extension (see Subsection~\ref{subsection-harmonic-map}). Then $F$ is quasi-conformal and, by conformal naturality, it is equivariant with respect to $\Gamma$ and $\Gamma'$. Hence $F$ descends to a quasi-conformal map $\hat F: X_0 \to \mathrm{gr}_\lambda(X_0)$, which is homotopic to the identity.
\end{proof}
Then we show the main Theorem of this subsection
\begin{theorem}
Let $X_0$ be a complete hyperbolic surface without boundaries and without cusps. Then for any $X \in \mathcal{T}_{QC}(X_0)$ there exists $\lambda \in \mathcal{ML}_b(X_0)$ a bounded measured lamination on $X_0$ such that $gr_{\lambda}(X_0) = X$.
\end{theorem}
\begin{proof}
Write $X_0 = \mathbb{H}^2/\Gamma$ and $X = \mathbb{H}^2/\Gamma_X$, where $\Gamma$ and $\Gamma_X$ are Fuchsian groups. Since $X \in \mathcal{T}_{QC}(X_0)$, there exists a $(\Gamma,\Gamma_X)$-equivariant quasi-symmetric homeomorphism $f: S^1 \to S^1$. By Lemma \ref{lemma-geometric-quasisymmetric-Approximation}, there exist cocompact Fuchsian groups $\Gamma_n$ and $\Gamma'_n$, and uniformly quasi-symmetric $(\Gamma_n,\Gamma'_n)$-equivariant homeomorphisms $f_n$, such that $\Gamma_n$ converges geometrically to $\Gamma$ and $f_n$ converge to $f$ uniformly. By the main theorem of \cite{DumasWolf2008}, there exists a sequence of $\Gamma_n$-invariant measured laminations $\tilde\lambda_n \in \mathcal{ML}_b(\mathbb{H}^2)$ such that $\mathrm{gr}(\tilde\lambda_n) = f_{\tilde\lambda_n} = f_n$. By Proposition \ref{prop-grafting-is-proper}, the $\tilde\lambda_n$ are uniformly bounded, so, up to extracting a subsequence, they converge to a bounded measured lamination $\tilde\lambda$. By continuity of grafting, $\mathrm{gr}(\tilde\lambda) = f_{\tilde\lambda} = f$. Moreover, since $\Gamma_n$ converges geometrically to $\Gamma$, the lamination $\tilde\lambda$ is $\Gamma$-invariant. Therefore, as explained just below Definition \ref{def-3.4}, $\tilde\lambda$ descends to a bounded measured lamination $\lambda \in \mathcal{ML}_b(X_0)$ satisfying $\mathrm{gr}_\lambda(X_0) = X$.
\end{proof}
\begin{remark}
Note that we didn't need the geometric convergence of $\Gamma_n$ to $\Gamma$, all we needed was that every $\gamma \in \Gamma$ is a limit of a subsequence $\gamma_{n_k} \in \Gamma_{n_k}$.
\end{remark}
\subsection{Smooth grafting on complete hyperbolic surfaces of first kind}\label{subsection-smooth-grafting-infinite-type}
In this subsection, we consider a complete hyperbolic surface $X_0 = \mathbb{H}^2/\Gamma$ without boundary and without cusps. We moreover assume that $\Gamma$ is of the first kind, that is, its limit set $\Lambda$ is the whole circle $S^1$. Then every $X \in \mathcal{T}_{QC}(X_0)$ is also of the first kind. We draw the reader's attention to the fact that being of the first kind is not a topological condition. Indeed, one can find two hyperbolic structures on $S$ such that one is of the first kind and the other of the second kind.\\
In that case, \cite{bonsanteSchlenkerMinimalLagrangian2010} gives a unique minimal Lagrangian diffeomorphism $m: (S,h_0) = X_0 \to (S,h) = X$ that is isotopic to the identity, after fixing the marking. Moreover, $m^*h = h_0(b\cdot, b\cdot)$, where $b$ is the Labourie operator. Fix $s > 0$. As in the closed surfaces and the universal cases, these results give a unique equivariant immersion $\sigma_s: \tilde S \to \mathbb{H}^3$. We denote by $I_s= cosh^2(\frac{s}{2})h_0$ and $B_s=-tanh(\frac{s}{2})b$ the pull back of the first fundamental form and the shape operator of $\sigma_s$, as in Section \ref{section-smooth-grafting}. We then define $SGr_s(X_0,X)$ to be the complex projective structure on $S$ obtained by pulling back the $\mathbb{CP}^1$ structure through the Gauss map of the equivariant immersion $\sigma$. Finally, by fixing $X_0$, varying $X \in \mathcal{T}_{QC}(X_0)$ and composing $\mathrm{Sgr}_s$ with the forgetful map $\pi: \mathcal{P}(S) \to \mathcal{T}(S)$, we obtain a map
\begin{align*}
sgr_s(X_0,\cdot): \mathcal{T}_{QC}(X_0) &\to \mathcal{T}_{QC}(X_0)\\
X &\mapsto \pi\big(\mathrm{Sgr}_s(X_0,X)\big).
\end{align*}
\begin{remark}
The fact that $\pi(\mathrm{Sgr}_s(X_0,X))$ belongs to $\mathcal{T}_{QC}(X_0)$ is proved exactly as in Proposition \ref{prop-stay-in}.
\end{remark}
Our main theorem in this subsection is the surjectivity of the map $\mathrm{sgr}_s(X_0,\cdot): \mathcal{T}_{QC}(X_0) \to \mathcal{T}_{QC}(X_0)$.

\begin{theorem}
Let $X_0$ be a complete hyperbolic surface without boundary and without cusps, of the first kind, and let $s > 0$.\\
Then the map
$$sgr_s(X_0,\cdot)\colon \mathcal{T}_{QC}(X_0) \to \mathcal{T}_{QC}(X_0)$$
is surjective.
\end{theorem}
\begin{proof}
Let $X_0 = \mathbb{H}^2/\Gamma$ be as described above, and let $X = \mathbb{H}^2/\Gamma_X \in \mathcal{T}_{QC}(X_0)$. Since $X_0$ is of the first kind, there exists a unique $(\Gamma,\Gamma_X)$-equivariant quasi-symmetric homeomorphism $f\colon S^1 \to S^1$. By Lemma \ref{lemma-geometric-quasisymmetric-Approximation}, there exists a sequence of uniformly quasi-symmetric homeomorphisms $f_n$ that are equivariant with respect to cocompact Fuchsian groups $(\Gamma_n,\Gamma'_n)$, where $\Gamma_n$ converges geometrically to $\Gamma$ and $f_n$ converge to $f$ uniformly on $S^1$. Since $\mathrm{sgr}_s$ is surjective on closed surfaces, there exist $(\Gamma_n,\Gamma''_n)$-equivariant quasi-symmetric homeomorphisms $f'_n$ such that $sgr_s(f'_n) = f_n$. By Proposition \ref{prop-sgr-proper}, the maps $f'_n$ are uniformly quasi-symmetric, so up to extracting a subsequence they converge to a $(\Gamma,\Gamma')$-equivariant quasi-symmetric homeomorphism $f'$. Denoting $Y = \mathbb{H}^2/\Gamma'$, it follows by continuity of $sgr_s$ that $\mathrm{sgr}_s(X_0,Y) = X$.
\end{proof}

\raggedbottom
\bibliographystyle{alpha}
\bibliography{main}

@article{KP94,
  author  = {Kulkarni, Ravi S. and Pinkall, Ulrich},
  title   = {A Canonical Metric for {M\"obius} Structures
             and Its Applications},
  journal = {Mathematische Zeitschrift},
  volume  = {216},
  number  = {1},
  pages   = {89--129},
  year    = {1994},
  doi     = {10.1007/BF02572311}
}

@incollection{KT92,
  author    = {Kamishima, Yoshinobu and Tan, Ser P.},
  title     = {Deformation Spaces on Geometric Structures},
  booktitle = {Aspects of Low-Dimensional Manifolds},
  series    = {Advanced Studies in Pure Mathematics},
  volume    = {20},
  pages     = {263--299},
  publisher = {Kinokuniya},
  address   = {Tokyo},
  year      = {1992},
  doi       = {10.2969/aspm/02010263}
}

@article{Gupta,
 author = {Gupta, Subhojoy and Mj, Mahan},
 title = {Meromorphic projective structures, grafting and the monodromy map},
 fjournal = {Advances in Mathematics},
 journal = {Adv. Math.},
 issn = {0001-8708},
 volume = {383},
 pages = {49},
 note = {Id/No 107673},
 year = {2021},
 language = {English},
 doi = {10.1016/j.aim.2021.107673},
 zbMATH = {7337365},
 Zbl = {1468.30072}
}

@article{Chen-Schlenker,
 author = {Chen, Qiyu and Schlenker, Jean-Marc},
 title = {Hyperbolic ends with particles and grafting on singular surfaces},
 fjournal = {Annales de l'Institut Henri Poincar{\'e}. Analyse Non Lin{\'e}aire},
 journal = {Ann. Inst. Henri Poincar{\'e}, Anal. Non Lin{\'e}aire},
 issn = {0294-1449},
 volume = {36},
 number = {1},
 pages = {181--216},
 year = {2019},
 language = {English},
 doi = {10.1016/j.anihpc.2018.05.001},
 zbMATH = {6998056},
 Zbl = {1408.83030}
}

@article{Tanigawa1997,
  author  = {Tanigawa, Harumi},
  title   = {Grafting, harmonic maps and projective
             structures on surfaces},
  journal = {Journal of Differential Geometry},
  volume  = {47},
  number  = {3},
  pages   = {399--419},
  year    = {1997},
  doi     = {10.4310/JDG/1214460545}
}

@article{ScannellWolf2002,
  author  = {Scannell, Kevin P. and Wolf, Michael},
  title   = {The grafting map of {Teichm\"uller} space},
  journal = {Journal of the American Mathematical Society},
  volume  = {15},
  number  = {4},
  pages   = {893--927},
  year    = {2002},
  doi     = {10.1090/S0894-0347-02-00395-8}
}

@article{DumasWolf2008,
  author  = {Dumas, David and Wolf, Michael},
  title   = {Projective structures, grafting,
             and measured laminations},
  journal = {Geometry \& Topology},
  volume  = {12},
  number  = {1},
  pages   = {351--386},
  year    = {2008},
  doi     = {10.2140/gt.2008.12.351}
}

@book{BenedettiBonsante2009,
  author    = {Benedetti, Riccardo and Bonsante, Francesco},
  title     = {Canonical {Wick} Rotations
               in 3-Dimensional Gravity},
  series    = {Memoirs of the American Mathematical Society},
  volume    = {198},
  note      = {No.~926},
  publisher = {American Mathematical Society},
  year      = {2009},
  doi       = {10.1090/memo/0926}
}

@article{Belraouti2017,
  author  = {Belraouti, Mehdi},
  title   = {Asymptotic behavior of {Cauchy}
             hypersurfaces in constant curvature
             space-times},
  journal = {Geometriae Dedicata},
  volume  = {190},
  pages   = {103--133},
  year    = {2017},
  doi     = {10.1007/s10711-017-0230-4}
}

@incollection{EpsteinMarden1987,
  author    = {Epstein, D. B. A. and Marden, A.},
  title     = {Convex Hulls in Hyperbolic Space,
               a Theorem of {Sullivan}, and Measured
               Pleated Surfaces},
  booktitle = {Analytical and Geometric Aspects
               of Hyperbolic Space},
  series    = {London Mathematical Society
               Lecture Note Series},
  volume    = {111},
  pages     = {113--253},
  publisher = {Cambridge University Press},
  year      = {1987}
}

@misc{Schlenker2024Weyl,
  author        = {Schlenker, Jean-Marc},
  title         = {On the {Weyl} Problem for Complete
                   Surfaces in the Hyperbolic
                   and Anti-de {Sitter} Spaces},
  year          = {2024},
  eprint        = {2012.14754},
  note          = {\href{https://arxiv.org/abs/2012.14754}{arXiv:2012.14754}},
  archivePrefix = {arXiv},
  primaryClass  = {math.DG}
}

@incollection{Thurston1986,
  author    = {Thurston, William P.},
  title     = {Earthquakes in Two-Dimensional
               Hyperbolic Geometry},
  booktitle = {Low-Dimensional Topology and Kleinian Groups},
  series    = {London Mathematical Society Lecture Note Series},
  volume    = {112},
  pages     = {91--112},
  publisher = {Cambridge University Press},
  year      = {1986}
}

@article{BelraoutiMesbahMessaci2025,
  author  = {Belraouti, Mehdi and Mesbah, Abderrahim
             and Messaci, Lamine},
  title   = {Asymptotic behavior of {Moncrief} lines
             in constant curvature space-times},
  journal = {Bulletin of the London Mathematical Society},
  volume  = {57},
  number  = {5},
  pages   = {1347--1359},
  year    = {2025},
  doi     = {10.1112/blms.70032}
}

@article{BonsanteSeppiSmillie2023,
  author  = {Bonsante, Francesco and Seppi, Andrea
             and Smillie, Peter},
  title   = {Complete {CMC} hypersurfaces in
             {Minkowski} $(n+1)$-space},
  journal = {Communications in Analysis and Geometry},
  volume  = {31},
  number  = {4},
  pages   = {799--845},
  year    = {2023},
  doi     = {10.4310/CAG.2023.v31.n4.a2}
}

@book{LehtoVirtanen1973,
  author    = {Lehto, Olli and Virtanen, Kaarlo I.},
  title     = {Quasiconformal Mappings in the Plane},
  series    = {Grundlehren der mathematischen Wissenschaften},
  volume    = {126},
  edition   = {Second},
  publisher = {Springer-Verlag},
  year      = {1973}
}

@book{FletcherMarkovic2007,
  author    = {Fletcher, Alastair and Markovi{\'c}, Vladimir},
  title     = {Quasiconformal Maps and {Teichm\"uller} Theory},
  series    = {Oxford Graduate Texts in Mathematics},
  volume    = {11},
  publisher = {Oxford University Press},
  year      = {2007}
}

@article{Bonsante2005,
  author  = {Bonsante, Francesco},
  title   = {Constant curvature $(2+1)$-spacetimes
             and projective structures},
  journal = {S\'eminaire de th\'eorie spectrale
             et g\'eom\'etrie},
  volume  = {23},
  pages   = {9--48},
  year    = {2005},
  doi     = {10.5802/tsg.230}
}

@book{canary2006fundamentals,
  editor    = {Canary, Richard D. and Epstein, David B. A.
               and Marden, Albert},
  title     = {Fundamentals of Hyperbolic Manifolds:
               Selected Expositions},
  series    = {London Mathematical Society Lecture Note Series},
  volume    = {328},
  publisher = {Cambridge University Press},
  year      = {2006},
  doi       = {10.1017/CBO9781139106986}
}

@article{BonsanteSeppi2017,
  author  = {Bonsante, Francesco and Seppi, Andrea},
  title   = {Spacelike convex surfaces with prescribed
             curvature in {$(2+1)$}-{Minkowski} space},
  journal = {Advances in Mathematics},
  volume  = {304},
  pages   = {434--493},
  year    = {2017},
  doi     = {10.1016/j.aim.2016.09.005}
}

@article{McMullen1998,
  author  = {McMullen, Curtis T.},
  title   = {Complex earthquakes and {Teichm\"uller} theory},
  journal = {Journal of the American Mathematical Society},
  volume  = {11},
  number  = {2},
  pages   = {283--320},
  year    = {1998},
  doi     = {10.1090/S0894-0347-98-00259-8}
}

@article{Wan1992,
  author  = {Wan, Tom Yau-Heng},
  title   = {Constant mean curvature surface, harmonic maps,
             and universal {Teichm\"uller} space},
  journal = {Journal of Differential Geometry},
  volume  = {35},
  number  = {3},
  pages   = {643--657},
  year    = {1992},
  doi     = {10.4310/jdg/1214448260}
}

@article{BonkEremenko2000,
  author  = {Bonk, Mario and Eremenko, Alexandre},
  title   = {Uniformly hyperbolic surfaces},
  journal = {Indiana University Mathematics Journal},
  volume  = {49},
  number  = {1},
  pages   = {61--80},
  year    = {2000},
  doi     = {10.1512/iumj.2000.49.1886}
}

@article{Milnor1983,
  author  = {Milnor, Tilla Klotz},
  title   = {Harmonic maps and classical surface theory
             in {Minkowski} 3-space},
  journal = {Transactions of the American Mathematical Society},
  volume  = {280},
  number  = {1},
  pages   = {161--185},
  year    = {1983},
  doi     = {10.1090/S0002-9947-1983-0712254-7}
}

@article{Markovic2017,
  author  = {Markovi{\'c}, Vladimir},
  title   = {Harmonic maps and the {Schoen} conjecture},
  journal = {Journal of the American Mathematical Society},
  volume  = {30},
  number  = {3},
  pages   = {799--817},
  year    = {2017},
  doi     = {10.1090/jams/881}
}

@article{BonsanteMondelloSchlenker2013,
  author  = {Bonsante, Francesco and Mondello, Gabriele and Schlenker, Jean-Marc},
  title   = {A cyclic extension of the earthquake flow {I}},
  journal = {Geometry \& Topology},
  volume  = {17},
  number  = {1},
  pages   = {157--234},
  year    = {2013},
  doi     = {10.2140/gt.2013.17.157}
}

@article{BonsanteMondelloSchlenker2015,
  author  = {Bonsante, Francesco and Mondello, Gabriele and Schlenker, Jean-Marc},
  title   = {A cyclic extension of the earthquake flow {II}},
  journal = {Annales scientifiques de l'\'Ecole Normale Sup\'erieure},
  series  = {4},
  volume  = {48},
  number  = {4},
  pages   = {811--859},
  year    = {2015},
  doi     = {10.24033/asens.2259}
}

@misc{Schlenker2026,
  author        = {Schlenker, Jean-Marc},
  title         = {Equivariant isometric immersions of surfaces
                   in hyperbolic space},
  year          = {2026},
  eprint        = {2609.32300},
  note          = {\href{https://arxiv.org/abs/2609.32300}{arXiv:2609.32300}},
  archivePrefix = {arXiv},
  primaryClass  = {math.DG},
  url           = {https://arxiv.org/abs/2609.32300}
}

@article{LiTam1993,
  author  = {Li, Peter and Tam, Luen-Fai},
  title   = {Uniqueness and regularity of proper harmonic maps},
  journal = {Annals of Mathematics},
  volume  = {137},
  number  = {1},
  pages   = {167--201},
  year    = {1993},
  doi     = {10.2307/2946622}
}

@article{labourieMinimalLagrangian1992,
  author  = {Labourie, Fran{\c{c}}ois},
  title   = {Surfaces convexes dans l'espace hyperbolique et {$\mathbf{C}P^1$}-structures},
  journal = {Journal of the London Mathematical Society},
  series  = {2},
  volume  = {45},
  number  = {3},
  pages   = {549--565},
  year    = {1992},
  doi     = {10.1112/jlms/s2-45.3.549}
}

@incollection{schoenMinimalLagrangian1993,
  author    = {Schoen, Richard M.},
  title     = {The role of harmonic mappings in rigidity and deformation problems},
  booktitle = {Complex Geometry (Osaka, 1990)},
  series    = {Lecture Notes in Pure and Applied Mathematics},
  volume    = {143},
  pages     = {179--200},
  publisher = {Marcel Dekker},
  address   = {New York},
  year      = {1993}
}

@article{bonsanteSchlenkerMinimalLagrangian2010,
  author  = {Bonsante, Francesco and Schlenker, Jean-Marc},
  title   = {Maximal surfaces and the universal {Teichm{\"u}ller} space},
  journal = {Inventiones Mathematicae},
  volume  = {182},
  number  = {2},
  pages   = {279--333},
  year    = {2010},
  doi     = {10.1007/s00222-010-0263-x}
}

@article{BDMS21,
  author  = {Bonsante, Francesco and Danciger, Jeffrey and
             Maloni, Sara and Schlenker, Jean-Marc},
  title   = {The induced metric on the boundary of the convex hull
             of a quasicircle in hyperbolic and anti de {Sitter} geometry},
  journal = {Geometry \& Topology},
  volume  = {25},
  number  = {6},
  pages   = {2827--2911},
  year    = {2021},
  doi     = {10.2140/gt.2021.25.2827}
}

@incollection{Hubbard1981,
  author    = {Hubbard, John H.},
  title     = {The monodromy of projective structures},
  booktitle = {Riemann Surfaces and Related Topics:
               Proceedings of the 1978 Stony Brook Conference},
  series    = {Annals of Mathematics Studies},
  volume    = {97},
  pages     = {257--275},
  publisher = {Princeton University Press},
  address   = {Princeton, NJ},
  year      = {1981}
}

@article{Mess2007,
  author  = {Mess, Geoffrey},
  title   = {Lorentz spacetimes of constant curvature},
  journal = {Geometriae Dedicata},
  volume  = {126},
  pages   = {3--45},
  year    = {2007}
}

@article{AlvarezSmith2021,
  author  = {Alvarez, S{\'e}bastien and Smith, Graham},
  title   = {Prescription de courbure des feuilles des laminations :
             retour sur un th{\'e}or{\`e}me de {Candel}},
  journal = {Annales de l'Institut Fourier},
  volume  = {71},
  number  = {6},
  year    = {2021},
  pages   = {2549--2593},
  doi     = {10.5802/aif.3476},
  url     = {https://doi.org/10.5802/aif.3476}
}

@article{BarbotBeguinZeghib2011,
  author  = {Barbot, Thierry and B{\'e}guin, Fran{\c{c}}ois and Zeghib, Abdelghani},
  title   = {Prescribing {Gauss} curvature of surfaces in 3-dimensional spacetimes:
             Application to the {Minkowski} problem in the {Minkowski} space},
  journal = {Annales de l'Institut Fourier},
  year    = {2011},
  volume  = {61},
  number  = {2},
  pages   = {511--591},
  doi     = {10.5802/aif.2622}
}

@article{KrasnovSchlenker2007,
  author  = {Krasnov, Kirill and Schlenker, Jean-Marc},
  title   = {Minimal surfaces and particles in 3-manifolds},
  journal = {Geometriae Dedicata},
  volume  = {126},
  year    = {2007},
  pages   = {187--254},
  doi     = {10.1007/s10711-007-9132-1}
}

@proceedings{LM01,
  editor    = {Lyubich, Mikhail and Milnor, John W. and Minsky, Yair N.},
  title     = {Laminations and Foliations in Dynamics, Geometry and Topology},
  series    = {Contemporary Mathematics},
  volume    = {269},
  publisher = {American Mathematical Society},
  year      = {2001},
  doi       = {10.1090/conm/269}
}

@article{AlessandriniLiuPapadopoulosSu2012,
  author  = {Alessandrini, Daniele and Liu, Lixin and
             Papadopoulos, Athanase and Su, Weixu},
  title   = {On various {Teichm{\"u}ller} spaces of a surface
             of infinite topological type},
  journal = {Proceedings of the American Mathematical Society},
  volume  = {140},
  number  = {2},
  pages   = {561--574},
  year    = {2012},
  doi     = {10.1090/S0002-9939-2011-10918-3}
}

@article{DouadyEarle1986,
  author  = {Douady, Adrien and Earle, Clifford J.},
  title   = {Conformally natural extension of homeomorphisms of the circle},
  journal = {Acta Mathematica},
  volume  = {157},
  pages   = {23--48},
  year    = {1986},
  doi     = {10.1007/BF02392590}
}

@article{Sullivan,
 author = {Sullivan, Dennis},
 title = {The density at infinity of a discrete group of hyperbolic motions},
 fjournal = {Publications Math{\'e}matiques},
 journal = {Publ. Math., Inst. Hautes {\'E}tud. Sci.},
 issn = {0073-8301},
 volume = {50},
 pages = {171--202},
 year = {1979},
 language = {English},
 doi = {10.1007/BF02684773},
 url = {https://eudml.org/doc/103962},
 zbMATH = {3685853},
 Zbl = {0439.30034}
}

@article{Scott,
 author = {Scott, Peter},
 title = {Subgroups of surface groups are almost geometric},
 fjournal = {Journal of the London Mathematical Society. Second Series},
 journal = {J. Lond. Math. Soc., II. Ser.},
 issn = {0024-6107},
 volume = {17},
 pages = {555--565},
 year = {1978},
 language = {English},
 doi = {10.1112/jlms/s2-17.3.555},
 zbMATH = {3640531},
 Zbl = {0412.57006}
}

@article{PapadopoulosII,
 author = {Liu, Lixin and Papadopoulos, Athanase},
 title = {Some metrics on {Teichm{\"u}ller} spaces of surfaces of infinite type},
 fjournal = {Transactions of the American Mathematical Society},
 journal = {Trans. Am. Math. Soc.},
 issn = {0002-9947},
 volume = {363},
 number = {8},
 pages = {4109--4134},
 year = {2011},
 language = {English},
 doi = {10.1090/S0002-9947-2011-05090-7},
 zbMATH = {5935743},
 Zbl = {1260.32003}
}

@article{Shiga,
 author = {Shiga, Hiroshige},
 title = {On a distance defined by the length spectrum on {Teichm{\"u}ller} space},
 fjournal = {Annales Academiae Scientiarum Fennicae. Mathematica},
 journal = {Ann. Acad. Sci. Fenn., Math.},
 issn = {1239-629X},
 volume = {28},
 number = {2},
 pages = {315--326},
 year = {2003},
 language = {English},
 url = {https://eudml.org/doc/123629},
 zbMATH = {2057275},
 Zbl = {1040.30025}
}

@article{Scannell,
 author = {Scannell, Kevin P.},
 title = {Flat conformal structures and the classification of de {Sitter} manifolds},
 fjournal = {Communications in Analysis and Geometry},
 journal = {Commun. Anal. Geom.},
 issn = {1019-8385},
 volume = {7},
 number = {2},
 pages = {325--345},
 year = {1999},
 language = {English},
 doi = {10.4310/CAG.1999.v7.n2.a6},
 zbMATH = {1309817},
 Zbl = {0941.53040}
}

@article{BenedettiGuadagnini2001,
  author  = {Benedetti, Riccardo and Guadagnini, Enore},
  title   = {Cosmological time in {$(2+1)$}-gravity},
  journal = {Nuclear Physics B},
  volume  = {613},
  number  = {1--2},
  pages   = {330--352},
  year    = {2001},
  doi     = {10.1016/S0550-3213(01)00386-8}
}

@article{BBZ03,
  author  = {Barbot, Thierry and B{\'e}guin, Fran{\c{c}}ois
             and Zeghib, Abdelghani},
  title   = {Feuilletages des espaces temps globalement hyperboliques
             par des hypersurfaces {\`a} courbure moyenne constante},
  journal = {Comptes Rendus. Math{\'e}matique},
  volume  = {336},
  number  = {3},
  pages   = {245--250},
  year    = {2003},
  doi     = {10.1016/S1631-073X(03)00019-0}
}

@article{BBZ07,
  author  = {Barbot, Thierry and B{\'e}guin, Fran{\c{c}}ois
             and Zeghib, Abdelghani},
  title   = {Constant mean curvature foliations of globally hyperbolic
             spacetimes locally modelled on {$\mathrm{AdS}_3$}},
  journal = {Geometriae Dedicata},
  volume  = {126},
  pages   = {71--129},
  year    = {2007},
  doi     = {10.1007/s10711-005-6560-7}
}

@article{ABBZ12,
  author  = {Andersson, Lars and Barbot, Thierry
             and B{\'e}guin, Fran{\c{c}}ois and Zeghib, Abdelghani},
  title   = {Cosmological time versus {CMC} time in spacetimes
             of constant curvature},
  journal = {Asian Journal of Mathematics},
  volume  = {16},
  number  = {1},
  pages   = {37--88},
  year    = {2012},
  doi     = {10.4310/AJM.2012.v16.n1.a2}
}

@article{Geroch1970,
  author  = {Geroch, Robert},
  title   = {Domain of dependence},
  journal = {Journal of Mathematical Physics},
  volume  = {11},
  number  = {2},
  pages   = {437--449},
  year    = {1970},
  doi     = {10.1063/1.1665157}
}

@article{Richards1963,
  author  = {Richards, Ian},
  title   = {On the classification of noncompact surfaces},
  journal = {Transactions of the American Mathematical Society},
  volume  = {106},
  number  = {2},
  year    = {1963},
  pages   = {259--269},
  doi     = {10.1090/S0002-9947-1963-0143186-0}
}

@article{BasmajianSaric2019,
  author        = {Basmajian, Ara and {\v{S}}ari{\'c}, Dragomir},
  title         = {Geodesically complete hyperbolic structures},
  journal       = {Mathematical Proceedings of the Cambridge Philosophical Society},
  volume        = {166},
  number        = {2},
  year          = {2019},
  pages         = {219--242},
  eprint        = {1508.02280},
  archivePrefix = {arXiv}
}

\end{document}